\documentclass[11pt]{amsart}
\usepackage{amsmath,amssymb,amsthm,mathtools}
\usepackage[margin=1.05in]{geometry}
\usepackage{booktabs}
\usepackage{xcolor}
\usepackage[pdftitle={Characters of E6(C), E7(C) and E8(C) at involutions},pdfauthor={Chayan Karmakar},colorlinks=true,linkcolor=blue!50!black,citecolor=blue!50!black]{hyperref}

\newcommand{\C}{\mathbb{C}}
\newcommand{\Z}{\mathbb{Z}}
\newcommand{\Q}{\mathbb{Q}}

\newcommand{\Zt}{\Z_{(2)}}
\newcommand{\Spin}{\mathrm{Spin}}
\newcommand{\Sp}{\mathrm{Sp}}
\newcommand{\SL}{\mathrm{SL}}
\newcommand{\GL}{\mathrm{GL}}
\newcommand{\Ga}{\widehat{G}}
\newcommand{\vp}{\varpi}
\newcommand{\cO}{\mathcal{O}}
\newcommand{\tr}{\operatorname{tr}}
\newcommand{\ord}{\operatorname{ord}}

\theoremstyle{plain}
\newtheorem{theorem}{Theorem}[section]
\newtheorem{proposition}[theorem]{Proposition}
\newtheorem{lemma}[theorem]{Lemma}
\newtheorem{corollary}[theorem]{Corollary}
\newtheorem*{theoremA}{Theorem A}
\newtheorem*{theoremB}{Theorem B}
\newtheorem*{theoremC}{Theorem C}
\newtheorem*{theoremD}{Theorem D}
\theoremstyle{definition}
\newtheorem{definition}[theorem]{Definition}
\newtheorem{example}[theorem]{Example}
\theoremstyle{remark}
\newtheorem{remark}[theorem]{Remark}

\title[Characters of $E_6(\C)$, $E_7(\C)$ and $E_8(\C)$ at involutions]{Characters of
	$E_6(\C)$, $E_7(\C)$ and $E_8(\C)$ at involutions}

\newcommand{\nppref}{\href{https://doi.org/10.48550/arXiv.2504.14684}{arXiv:2504.14684}}
\newcommand{\fourref}{\href{https://doi.org/10.48550/arXiv.2610.05116}{arXiv:2610.05116}}
\begin{document}
	
	\begin{abstract}
		Let $G$ be a simply connected complex group of type $E_6$, $E_7$ or
		$E_8$. We determine necessary and sufficient conditions for an
		irreducible character $\chi_\lambda$ of $G$ to vanish at an element
		$t$ of adjoint order two and compute its value when it is nonzero.
		Put $\nu=\lambda+\rho$. We compare the numbers of roots in the
		centralizers of $t$ and $\nu(-1)$ in $G$ and its dual group,
		respectively. If the dual centralizer has more roots, the character
		vanishes. If the two numbers coincide, the character value is, up to
		a central character, a signed power of two times the dimension of an
		irreducible representation.

		When the dual centralizer has fewer roots, the action of the centre
		forces the character to vanish in one case in type $E_7$. In all
		remaining cases, $\nu\in W\rho+2P$, and $\chi_\lambda(t)$ is nonzero
		and has the same $2$-adic valuation as the character value at the
		principal involution. Up to sign, the ratio of these two values is
		given by an irreducible invariant polynomial of degree $3$, $4$ or
		$8$ evaluated at a Weyl translate of $\nu$. We also express the
		character value as a power of two times an alternating sum of
		dimensions. For the two outer involution classes of $E_6$, we express
		the normalized traces in terms of dimensions of irreducible
		representations of $F_4$ and $\Sp(8,\C)$, respectively.
	\end{abstract}
	
	\subjclass[2020]{Primary 22E46, 20G05; Secondary 17B10, 17B22, 20G41}
	\keywords{Character values, involutions, exceptional groups, Weyl character formula,
		twining characters, dual group}
	\author{Chayan Karmakar}
	\dedicatory{\normalfont Department of Mathematics, Indian Institute of Technology Bombay,\\
    Powai, Mumbai 400076, India\\
    Corresponding author: \href{mailto:karmakar.baban28@gmail.com}{\texttt{karmakar.baban28@gmail.com}}}
    \maketitle

	\section{Introduction}
	
	Let $V_\lambda$ be the irreducible representation of a connected
	complex reductive group $G$ with highest weight $\lambda$, and
	write $\chi_\lambda$ for its character. If $t$ has order two,
	$\chi_\lambda(t)$ is the difference of the dimensions of the $+1$
	and $-1$ eigenspaces of $t$ on $V_\lambda$. For which highest weights
	do the two eigenspaces have the same dimension?

	Kostant~\cite{Kos} proved that at the principal element of adjoint order
	equal to the Coxeter number, each irreducible character takes one of the
	values $0,\pm1$. For the general linear group, Littlewood and
	Richardson~\cite{LR} and Prasad~\cite{Pr} obtained product formulas for
	characters at elements twisted by roots of unity. Ayyer and
	Kumari~\cite{AK} treated the other classical groups. For a connected
	reductive group, Nadimpalli, Pattanayak and Prasad studied
	the principal torsion elements $\exp(2\pi i\rho^\vee/m)$ in their
    preprint \emph{Character theory at a torsion element} (\nppref). See also
	Polo~\cite{Polo} and Reeder~\cite{Re2}.

	We considered this question for the classical
	groups~\cite{Kar} and for $F_4(\C)$ (\fourref). In $F_4$ the two classes of involutions
	give the same vanishing criterion. In $E_6$, $E_7$ and $E_8$ the
	answer depends on the class. For example, the character of the
	$56$-dimensional representation of $E_7$ vanishes at the principal
	involution and takes the values $8$ and $-8$ at the two lifts of
	type $D_6+A_1$.

	There is nevertheless a relation between the values at different
	classes. Whenever the principal value is nonzero, every other inner
	class gives a nonzero value with exactly the same $2$-adic valuation.
	We determine the ratio of these values in Theorem~B.
	
	\subsection{Set-up}
	Throughout, $G$ is the simply connected group of type $E_6$, $E_7$ or $E_8$ over $\C$, and
	we use Bourbaki's labelling~\cite{Bou}. By an \emph{inner involution} we mean a
	non-central element $t\in G$ with $t^2=1$, or, for $E_7$, with $t^2\in Z(G)=\{1,z\}$.
	Every element whose image in the adjoint group $G_{\mathrm{ad}}$ has order $2$ is the
	product of an inner involution and a central element $c$, and multiplying by $c$ multiplies
	$\chi_\lambda$ by the scalar $\lambda(c)$. For $E_7$, two of the three classes of
	involutions of $G_{\mathrm{ad}}$ lift only to elements of order $4$ with square $z$. Write $\lambda=\sum a_i\vp_i$ and
	\[
	\nu=\lambda+\rho=\sum_i n_i\vp_i,\qquad n_i=a_i+1 .
	\]
	Let $P$ be the weight lattice and $Q$ the root lattice. The inner involutions are listed
	in Table~\ref{tab:classes}; there are two classes for $E_6$, four for $E_7$ (the two
	classes $t_{D_6A_1}^{\pm}$ differ by $z$) and two for $E_8$. In each case exactly one
	class is the principal involution $C_2=\exp(\pi i\rho^\vee)$. For $E_6$ and $E_8$ this
	is $\rho^\vee(-1)$; for $E_7$ we have $\rho^\vee\notin Q^\vee$, so $\rho^\vee$ is not a
	cocharacter of $T$, and $C_2$ has order $4$ with $C_2^2=z$.
	
	\subsection{Residues modulo \texorpdfstring{$2P$}{2P} and the dual group}
	Fix $\nu_0\in P$ and write $\nu=\nu_0+2\mu$. Translation by $2\mu$
	multiplies each phase in the Weyl numerator by $\mu(t^2)$
	(Lemma~\ref{lem:phase}). This factor is $1$ for $\mu\in Q$.
	On removing it, we obtain a polynomial in $\nu$ on $\nu_0+2P$.
	The residue $\bar\nu$ determines an element $\hat s_\nu=\nu(-1)$
	of the dual torus. Its centralizer in $\Ga$ has root system
	\[
	B_\nu=\{\beta\in\Phi:\ \langle\nu,\beta^\vee\rangle\ \text{is even}\}.
	\]
	Write $\Phi_t$ for the root system of $Z_G(t)$. In $P/2P$ we denote
	the orbit of $\bar\rho$ by $W\rho$.
	
	\begin{theoremA}[Theorems~\ref{thm:reduction}, \ref{thm:principal}, \ref{thm:matched}]
		Let $t$ be an inner involution and $\lambda$ a dominant weight.
		\begin{enumerate}
			\item If $|B_\nu|>|\Phi_t|$, then $\chi_\lambda(t)=0$.
			\item If $|B_\nu|=|\Phi_t|$, then $B_\nu$ and $\Phi_t$ have the same type, and
			$\chi_\lambda(t)=\pm\kappa_t\, d_\lambda$, where $d_\lambda$ is the dimension of an
			explicit irreducible representation of the simply connected group with root system
			$B_\nu$ and $\kappa_t$ depends only on $t$ (Table~\ref{tab:kappa}).
			\item If $|B_\nu|<|\Phi_t|$, then $t$ is not the principal involution, and
			either $\nu\in W\rho+2P$ or $G=E_7$, $t=t_{E_6}$ and $\lambda\notin Q$. In the
			second case $\chi_\lambda(t)=0$, because $t$ is conjugate to $tz$ and $z$ acts on
			$V_\lambda$ by $-1$.
		\end{enumerate}
	\end{theoremA}
	
	For the principal involution $C_2$, part~(2) recovers the case $m=2$
	of Nadimpalli, Pattanayak and Prasad (Theorem~4.1 of \nppref).
	The values of $\kappa_{C_2}$ are $\tfrac12,\tfrac18,\tfrac1{16}$ in
	types $E_6,E_7,E_8$, respectively. For each non-principal class $t$,
	exactly one residue orbit $\cO_t$ satisfies $|B_\nu|=|\Phi_t|$.
	With the base points of Table~\ref{tab:kappa}, we obtain
	\[
	\kappa_t=-2^{6}\ (E_6,\ t_{D_5}),\qquad \pm2^{2}\ (E_7,\ t^{\pm}_{D_6A_1}),\qquad
	2^{12}\ (E_7,\ t_{E_6}),\qquad 2^{11}\ (E_8,\ t_{E_7A_1}),
	\]
	where Theorem~\ref{thm:matched} specifies the signs.
	On $W\rho+2P$ the two root counts differ for every non-principal
	class. The quotient that replaces the constant $\kappa_t$ is the
	subject of Theorem~B.
	
	\begin{theoremB}[Theorems~\ref{thm:2adic}, \ref{thm:halving}, \ref{thm:reduced} and
		Proposition~\ref{prop:nonlinear}]
		Let $t$ be a non-principal inner involution and $\nu\in W\rho+2P$ (the
		\emph{alternating-sum regime}).
		\begin{enumerate}
			\item The ratio $\chi_\lambda(t)/\chi_\lambda(C_2)$ belongs to
			$\Zt^\times$. In particular, $\chi_\lambda(t)$ is nonzero and has
			the same $2$-adic valuation as $\chi_\lambda(C_2)$. On this orbit
			$\chi_\lambda(t)$ cannot be expressed as a constant times a product
			of affine linear forms in $\nu$.
			\item (Alternating sum.) The coset sum for $\chi_\lambda(t)$ splits into two parts with
			equal sums, so $\chi_\lambda(t)$ is $2^{1-M}$ times an alternating sum of $12$, $28$,
			$28$ or $56$ dimensions of irreducible representations of the centralizer $Z_G(t)$,
			for $t=t_{D_5}$, $t^\pm_{D_6A_1}$, $t_{E_6}$, $t_{E_7A_1}$; here $M=16,32,27,56$.
			\item (Reduced factorization.) $\chi_\lambda(t)=\pm\,d_0^{-1}\,d_\lambda\,g_t(w\nu)$,
			where $d_\lambda$ is the dimension of an irreducible representation of
			$H_{W\rho}$ of Definition~\ref{def:dlambda}, namely $\SL_6\times\SL_2$,
			$\SL_8$ or $\Spin_{16}$. The invariant polynomial $g_t$ is irreducible
			over $\C$ and has degree $4$, $3$, $8$ or $8$, respectively, in the
			order of the four cases in part~(2).
		\end{enumerate}
	\end{theoremB}
	
	Since $\chi_\lambda(C_2)=\pm d_\lambda/d_0$, part~(3) gives
	$\chi_\lambda(t)=\pm\chi_\lambda(C_2)\,g_t(w\nu)$, with
	$g_t(w\nu)\in1+2\Zt$. To state the vanishing criteria directly in
	terms of $\lambda$, write $|\nu|^2=(\nu,\nu)$ and normalize the form
	by $(\alpha,\alpha)=2$. Recall that $\nu\in2P$ precisely when every
	$a_i$ is odd.
	
	\begin{theoremC}[Theorem~\ref{thm:vanishing}]
		\leavevmode
		\begin{enumerate}
			\item[$E_6$:] $\chi_\lambda(C_2)\neq0\iff\tfrac32|\nu|^2$ is odd;\quad
			$\chi_\lambda(t_{D_5})=0\iff$ all $a_i$ are odd.
			\item[$E_7$:] $\chi_\lambda(C_2)\neq0\iff 2|\nu|^2\equiv7\pmod 8$;\quad
			$\chi_\lambda(t_{E_6})\neq0\iff\lambda\in Q$;\quad
			$\chi_\lambda(t^\pm_{D_6A_1})=0\iff$ all $a_i$ are odd or
			$2|\nu|^2\equiv3\pmod 8$.
			\item[$E_8$:] $\chi_\lambda(C_2)\neq0\iff\nu\notin2P$ and $\tfrac12|\nu|^2$ is
			even;\quad $\chi_\lambda(t_{E_7A_1})=0\iff$ all $a_i$ are odd.
		\end{enumerate}
	\end{theoremC}
	
	The group $E_6$ also has outer involutions: elements $\sigma s$ of
	$G\rtimes\langle\sigma\rangle$, where $\sigma$ is the diagram automorphism, with
	$(\sigma s)^2=1$. There are two classes, with centralizers of types $F_4$ and $C_4$. The
	trace of $\sigma s$ on $V_\lambda$ makes sense when $\lambda$ is $\sigma$-stable, that is,
	$a_1=a_6$ and $a_3=a_5$.
	
	\begin{theoremD}[Theorem~\ref{thm:outer}]
		Let $\lambda=(a_1,a_2,a_3,a_4,a_3,a_1)$ be $\sigma$-stable, and let $\sigma$ act on
		$V_\lambda$ fixing a highest weight vector. Then $\tr(\sigma\mid V_\lambda)$ is the
		dimension of the irreducible representation of $F_4(\C)$ with highest weight
		$(a_1,a_3,a_4,a_2)$. At the other class $\sigma s_0$, the trace equals the character of
		$F_4(\C)$ with highest weight $(a_1,a_3,a_4,a_2)$ at its $\Spin(9,\C)$ involution. In
		particular $\tr(\sigma s_0\mid V_\lambda)=0$ if and only if $a_2$ and $a_4$ are both
		odd. Otherwise it equals $(-1)^{a_2+a_4}\,\tfrac18$ times the dimension of an explicit
		irreducible representation of $\Sp(8,\C)$, the simply connected cover of
		the fixed group $\mathrm{PSp}(8,\C)$. Equivalently, the trace is
		$(-1)^{a_2+a_4}2^{-7}$ times an irreducible dimension for $\Spin(9,\C)$.
	\end{theoremD}
	
	\subsection{Outline of the proofs}
	To evaluate the Weyl character formula at $t$, we approach $t$ through
	regular elements of the torus, as in~\cite{Kar} and in the $F_4$ preprint (\fourref). After removing
	the factor $\mu(t^2)$ on the coset $\nu_0+2P$, the numerator in
	Proposition~\ref{prop:singular} becomes a polynomial of degree at most
	$|\Phi_t^+|$. It is alternating under $W(B_{\nu_0})$, hence divisible
	by the product of the positive coroot forms of $B_{\nu_0}$. This proves
	vanishing when $|B_{\nu_0}|>|\Phi_t|$. When equality holds, one value
	determines the constant quotient.

	On $\rho+2P$ the product of coroot forms is common to all classes.
	It cancels when we divide by the principal value. After accounting
	for the central factors, the ratio
	\[
	 \frac{\mu(C_2^2)}{\mu(t^2)}\,\frac{\chi_{2\mu}(t)}{\chi_{2\mu}(C_2)}
	\]
	is a polynomial of degree at most $4$, $3$, $8$ or $8$, in the order
	of Theorem~B. To prove that it takes values in $1+2\Zt$ throughout
	the lattice, it suffices by Lemma~\ref{lem:newton} to check the
	points of a finite simplex. The values at these same points determine
	the polynomial and allow us to compare the two sums in Theorem~B.
	We prove irreducibility by exhibiting a smooth plane section.

	For the outer classes of $E_6$ we use Jantzen's twining formula in
	the form given by Kumar, Lusztig and Prasad~\cite{KLP}. It reduces
	the two traces to the values of an $F_4$ character at the identity
	and at the involution with centralizer $\Spin(9,\C)$.
	
	\section{Preliminaries}\label{sec:prelim}
	
	Throughout, $G$ is simply connected of type $E_6$, $E_7$ or $E_8$, with maximal torus $T$,
	root system $\Phi$, positive roots $\Phi^+$, simple roots $\alpha_1,\dots,\alpha_n$ in
	Bourbaki's labelling~\cite{Bou}, Weyl group $W$ and $\varepsilon(w)=\det(w)$. Since $G$ is
	simply laced, we normalize the invariant form by $(\alpha,\alpha)=2$ and identify each
	coroot $\alpha^\vee$ with $\alpha$. The character lattice $X^*(T)$ is the weight lattice
	$P$, with basis the fundamental weights $\vp_i$, and the cocharacter lattice $X_*(T)$ is the
	coroot lattice $Q^\vee$; $\vp_i^\vee$ are the fundamental coweights and
	$\langle\ ,\ \rangle$ is the pairing between $P$ and $Q^\vee\otimes\Q$. (Sections~\ref{ss:weyl} and~\ref{ss:inv} hold for any reduced root system; in
	Section~\ref{sec:outer} they are also applied to $F_4$ and $C_4$.)
	
	\subsection{The Weyl character and dimension formulas}\label{ss:weyl}
	For $\nu$ in the weight lattice $P=X^*(T)$ we put
	$A_\nu=\sum_{w\in W}\varepsilon(w)e^{w\nu}$. For a dominant weight $\lambda$ the Weyl character formula and the
	Weyl denominator formula read
	\[
	\chi_\lambda=\frac{A_{\lambda+\rho}}{A_\rho},\qquad
	A_\rho=e^{\rho}\prod_{\alpha\in\Phi^+}\bigl(1-e^{-\alpha}\bigr)
	=\prod_{\alpha\in\Phi^+}\bigl(e^{\alpha/2}-e^{-\alpha/2}\bigr)
	\]
	on the regular set, and $\chi_\lambda$ is continuous on $T$. For a reduced root system $\Psi$ with
	positive system $\Psi^+$ and Weyl vector $\rho_\Psi$ we put
	\[
	D_\Psi(\eta)=\prod_{\beta\in\Psi^+}\frac{\langle\eta,\beta^\vee\rangle}{\langle\rho_\Psi,\beta^\vee\rangle}.
	\]
	By Weyl's dimension formula, if $\eta$ is integral, regular and dominant for $\Psi^+$, then
	$D_\Psi(\eta)$ is the dimension of the irreducible representation with highest weight
	$\eta-\rho_\Psi$ of the simply connected group with root system $\Psi$. Moreover
	$D_\Psi(u\eta)=\varepsilon(u)D_\Psi(\eta)$ for $u\in W(\Psi)$. For $t\in T$ we put
	$\Phi_t=\{\alpha\in\Phi:\alpha(t)=1\}$, $\Phi_t^+=\Phi_t\cap\Phi^+$, $W_t=W(\Phi_t)$,
	\[
	P_t(\eta)=\prod_{\beta\in\Phi_t^+}\langle\eta,\beta^\vee\rangle,\qquad
	D_t=D_{\Phi_t}=\frac{P_t}{P_t(\rho_t)},
	\]
	where $\rho_t$ is half the sum of the roots in $\Phi_t^+$. Applying the denominator formula to the
	dual root system, whose Weyl vector is $\rho^\vee$, gives the \emph{principal specialization}
	\[
	A_\nu\bigl(\exp(z\rho^\vee)\bigr)=\prod_{\alpha\in\Phi^+}2\sinh\bigl(\tfrac z2\langle\nu,\alpha^\vee\rangle\bigr)
	\qquad(\nu\in P,\ z\in\C),
	\]
	which is used in the proof of Theorem~\ref{thm:principal}(3).
	
	\subsection{Involutions, Kac coordinates and symmetric pairs}\label{ss:kac}
	An element of finite order of $T$ is $t=\exp(2\pi ix)$ with $x\in Q^\vee\otimes\Q$, and
	$\mu(t)=e^{2\pi i\langle\mu,x\rangle}$. Since $G$ is simply connected, $Z_G(t)$ is
	connected~\cite{St}, with root system $\Phi_t$ and Weyl group
	$W_t=\mathrm{Stab}_W(t)$, and two elements of $T$ are $G$-conjugate if and only if they
	are $W$-conjugate. Let $\theta=\sum m_i\alpha_i$ be the highest root and $m_0=1$. By
	Kac~\cite[Ch.~8]{Kac}, conjugacy classes of elements of exact order
	two in $G_{\mathrm{ad}}$ correspond to primitive tuples
	$(s_0;s_1,\ldots,s_n)$ of nonnegative integers satisfying
	$s_0+\sum_{i=1}^n m_is_i=2$, modulo the action of the centre on the
	extended diagram. Primitivity means $\gcd(s_0,\ldots,s_n)=1$.
	Thus one node of mark two has label one, or two nodes of mark one
	have label one, with all other labels zero. The latter pair may
	include node $0$. The element is the image of $\exp(2\pi ix)$ with
	$x=\frac12\sum_{i\ge1}s_i\vp_i^\vee$, and the nodes with $s_i=0$ (including $\alpha_0=-\theta$ when
	$s_0=0$) form a simple system of $\Phi_t$. The marks are
	\[
	E_6\colon(1;1,2,2,3,2,1),\qquad E_7\colon(1;2,2,3,4,3,2,1),\qquad E_8\colon(1;2,3,4,6,5,4,3,2).
	\]
	An involution $t$ of $G_{\mathrm{ad}}$ defines a symmetric pair $(\mathfrak g,\mathfrak k)$ with
	$\mathfrak g=\mathfrak k\oplus\mathfrak p$ and $\mathfrak k=\mathfrak g^t$, and
	$\operatorname{tr}(\operatorname{Ad}t)=\dim\mathfrak k-\dim\mathfrak p$. This number is
	$-\delta$, where $E_{n(\delta)}$ is the corresponding real form in Cartan's
	notation~\cite[Ch.~X]{Hel} and $\delta=\dim\mathfrak p-\dim\mathfrak k$ is its character.
	The adjoint values in Table~\ref{tab:classes} therefore give a check on the computations.
	
	\subsection{The dual group}\label{ss:dual}
	Let $\Ga$ be the dual group of $G$; it is the adjoint group of the same type, with maximal
	torus $\widehat T$ satisfying $X_*(\widehat T)=P$. For $\nu\in P$ put $\hat s_\nu=\nu(-1)\in
	\widehat T$; it depends only on $\bar\nu\in P/2P$, and two such elements are conjugate in $\Ga$
	if and only if the residues lie in one $W$-orbit. The roots of the identity component of
	$Z_{\Ga}(\hat s_\nu)$ are the coroots $\beta^\vee$ (identified with $\beta$) for $\beta$ in
	\[
	B_\nu=\{\beta\in\Phi:\ \langle\nu,\beta^\vee\rangle\in2\Z\}.
	\]
	This is a closed root subsystem of $\Phi$ that depends only on $\bar\nu$, and
	$B_{u\nu}=uB_\nu$ for $u\in W$. We write $B_\nu^+=B_\nu\cap\Phi^+$. The stabilizer of
	$\bar\nu$ in $W$ contains $W(B_\nu)$, and may be larger because centralizers in the adjoint
	group $\Ga$ need not be connected.
	
	\subsection{Invariant and anti-invariant polynomials}\label{ss:inv}
	Let $\Psi\subset\Phi$ be a closed subsystem. If a polynomial function $F$ on $P\otimes\C$ satisfies
	$F\circ s_\beta=-F$ for all $\beta\in\Psi$, then $F$ vanishes on each reflecting hyperplane and is
	divisible by each linear form $\langle\cdot,\beta^\vee\rangle$, $\beta\in\Psi^+$; these forms are pairwise
	non-proportional, so
	\[
	F=\prod_{\beta\in\Psi^+}\langle\cdot,\beta^\vee\rangle\cdot F_1,\qquad F_1\ \text{invariant under }W(\Psi).
	\]
	By Chevalley's theorem the invariants of $W(\Psi)$ form a polynomial algebra, generated by the
	basic invariants of the components together with the linear forms vanishing on the span of
	$\Psi$. For type $A_k$, in coordinates $x_1,\dots,x_{k+1}$ with $\sum x_j=0$ and
	$x_j-x_{j+1}=\langle\eta,\gamma_j^\vee\rangle$ along a chain $\gamma_1,\dots,\gamma_k$ of simple
	roots, they are the power sums $p_2,\dots,p_{k+1}$; for $D_8$, in the coordinates of
	Section~\ref{sec:alternating}, they are $p_2,p_4,\dots,p_{14}$ and $e_8=x_1\cdots x_8$.
	
	\section{The inner involutions}\label{sec:notation}
	
	By Section~\ref{ss:kac} (see also~\cite{Re1}), the involutions of $G_{\mathrm{ad}}$ are
	given by Kac coordinates with $\sum_i m_is_i=2$, and the centralizer is read off from the
	extended Dynkin diagram by deleting the nodes with $s_i\neq0$. We choose the
	representatives $t=\exp(2\pi ix)$ listed in Table~\ref{tab:classes}. For $t_{D_5}$ we take
	$x=\tfrac32\vp_1^\vee$ instead of $\tfrac12\vp_1^\vee$; this changes $t$ by a central
	element and makes $t^2=1$.
	
	\begin{table}[ht]
		\centering
		\renewcommand{\arraystretch}{1.15}
		\begin{tabular}{@{}llllcccrl@{}}
			\toprule
			$G$ & class & $x$ & $\Phi_t$ & $|\Phi_t^+|$ & $|W/W_t|$ & $\ord(t)$ &
			$\chi_{\mathrm{adj}}(t)$ & real form\\
			\midrule
			$E_6$ & $t_{D_5}$ & $\tfrac32\vp_1^\vee$ & $D_5$ & $20$ & $27$ & $2$ & $14$ & $E_{6(-14)}$ (EIII)\\
			& $C_2=t_{A_5A_1}$ & $\tfrac12\vp_2^\vee$ & $A_5+A_1$ & $16$ & $36$ & $2$ & $-2$ & $E_{6(2)}$ (EII)\\
			\midrule
			$E_7$ & $t^{+}_{D_6A_1}$ & $\tfrac12\vp_1^\vee$ & $D_6+A_1$ & $31$ & $63$ & $2$ &
			$5$ & $E_{7(-5)}$ (EVI)\\
			& $t^{-}_{D_6A_1}=zt^{+}_{D_6A_1}$ & & $D_6+A_1$ & $31$ & $63$ & $2$ & $5$ & $E_{7(-5)}$ (EVI)\\
			& $C_2=t_{A_7}$ & $\tfrac12\vp_2^\vee$ & $A_7$ & $28$ & $72$ & $4$ & $-7$ & $E_{7(7)}$ (EV)\\
			& $t_{E_6}$ & $\tfrac12\vp_7^\vee$ & $E_6$ & $36$ & $56$ & $4$ & $25$ & $E_{7(-25)}$ (EVII)\\
			\midrule
			$E_8$ & $C_2=t_{D_8}$ & $\tfrac12\vp_1^\vee$ & $D_8$ & $56$ & $135$ & $2$ & $-8$ & $E_{8(8)}$ (EVIII)\\
			& $t_{E_7A_1}$ & $\tfrac12\vp_8^\vee$ & $E_7+A_1$ & $64$ & $120$ & $2$ & $24$ & $E_{8(-24)}$ (EIX)\\
			\bottomrule
		\end{tabular}
		\medskip
		\caption{Inner involutions of $G$. The column $\chi_{\mathrm{adj}}(t)$ is the value of
			the adjoint character, which equals $\dim\mathfrak k-\dim\mathfrak p$ for the
			corresponding symmetric pair $(\mathfrak g,\mathfrak k)$; it is $-\delta$ for
			the real form $E_{n(\delta)}$ listed in the last column (see~\cite[Ch.~X]{Hel}; Cartan's notation in
			parentheses).}
		\label{tab:classes}
	\end{table}
	
	\begin{proposition}\label{prop:classes}
		Up to conjugacy, the elements of Table~\ref{tab:classes} are all the inner
		involutions of $G$.
	\end{proposition}
	
	\begin{proof}
		The Kac coordinates with $\sum m_is_i=2$ give two classes in $E_6$ (with centralizers
		$D_5T_1$ and $A_5A_1$), three in $E_7$ ($E_6T_1$, $D_6A_1$, $A_7$) and two in $E_8$
		($E_7A_1$, $D_8$); see~\cite[Ch.~8]{Kac} or~\cite[Sections~3--4]{Re1}. The roots $\alpha$
		with $\langle\alpha,x\rangle\in\Z$ form the root system in the fourth column, so the
		elements of the table represent these classes. It remains to determine the lifts to
		$G$. The fibre of $G\to G_{\mathrm{ad}}$ over a class is a union of classes permuted by
		multiplication by the centre $Z(G)$.
		
		For $E_8$ the centre is trivial. For $E_6$ the centre has order $3$, so each involution
		of $G_{\mathrm{ad}}$ has exactly one lift of order $2$ (the other two lifts have
		order $6$); for $x=\tfrac32\vp_1^\vee$ we have $2x=3\vp_1^\vee\in Q^\vee$, and
		$\vp_2^\vee\in Q^\vee$, so the elements in the table have order $2$.
		
		For $E_7$ the centre is $\{1,z\}$ with $z=\exp(2\pi i\vp_7^\vee)$, and $\vp_i^\vee\in
		Q^\vee$ exactly for $i\in\{1,3,4,6\}$. Hence $t^{+}_{D_6A_1}$ has order $2$, while the
		elements with $x=\tfrac12\vp_2^\vee$ and $x=\tfrac12\vp_7^\vee$ have order $4$ and square
		$z$. Since $w_0=-1$ in $W(E_7)$, every element of $T$ is conjugate to its inverse. For
		$t$ with $t^2=z$ this gives $tz=t^{-1}\sim t$, so these classes have a single lift. For
		$t=t^{+}_{D_6A_1}$ the elements $t$ and $zt$ are not conjugate, since
		$\chi_{\vp_7}(t)=8$ and $\chi_{\vp_7}(zt)=-8$ (Section~\ref{sec:examples}).
	\end{proof}
	
	The centre acts on $V_\lambda$ by a character. For $E_7$, $z$ acts by $\lambda(z)$, which
	is $1$ if $\lambda\in Q$ and $-1$ otherwise; and $\lambda\in Q$ if and only if
	$a_2+a_5+a_7$ is even. Thus
	\begin{equation}\label{eq:tminus}
		\chi_\lambda(t^-_{D_6A_1})=(-1)^{a_2+a_5+a_7}\,\chi_\lambda(t^+_{D_6A_1}),
	\end{equation}
	and we mostly work with $t^+_{D_6A_1}$.
	
	\begin{lemma}\label{lem:E7central}
		Let $G=E_7$, let $t$ be $t_{A_7}$ or $t_{E_6}$, and let $\lambda\notin Q$. Then
		$\chi_\lambda(t)=0$.
	\end{lemma}
	
	\begin{proof}
		As in the proof of Proposition~\ref{prop:classes}, $t$ is conjugate to $tz$. Hence
		$\chi_\lambda(t)=\chi_\lambda(tz)=\lambda(z)\chi_\lambda(t)=-\chi_\lambda(t)$.
	\end{proof}
	
	\section{The Weyl character formula at singular elements}\label{sec:singular}
	
	\begin{proposition}\label{prop:singular}
		Let $t\in T$ and, for $\nu\in P$,
		\[
		N_t(\nu)=\sum_{w\in W}\varepsilon(w)\,(w\nu)(t)\,P_t(w\nu).
		\]
		Then $N_t(\rho)\neq0$, and for every dominant weight $\lambda$,
		\[
		\chi_\lambda(t)=\frac{N_t(\lambda+\rho)}{N_t(\rho)}.
		\]
	\end{proposition}
	
	\begin{proof}
		For $\nu\in P$ let $A_\nu=\sum_{w\in W}\varepsilon(w)e^{w\nu}$, so that
		$\chi_\lambda=A_{\lambda+\rho}/A_\rho$ on the regular set. Choose $H$ in the Lie algebra
		of $T$ with $\langle\alpha,H\rangle\neq0$ for all roots $\alpha$, and put
		$x_s=t\exp(sH)$ for $s\in\C$. Then
		\[
		A_\nu(x_s)=\sum_{k\ge0}\frac{s^k}{k!}\,p_k(H),\qquad
		p_k(H)=\sum_{w\in W}\varepsilon(w)\,(w\nu)(t)\,\langle w\nu,H\rangle^k .
		\]
		For $u\in W_t$ we have $(u\eta)(t)=\eta(u^{-1}t)=\eta(t)$, and the substitution
		$w\mapsto uw$ gives $p_k(u^{-1}H)=\varepsilon(u)p_k(H)$. Thus $p_k$ is
		$W_t$-anti-invariant as a polynomial in $H$; it is divisible by
		$\pi_t(H)=\prod_{\beta\in\Phi_t^+}\langle\beta,H\rangle$, and vanishes for
		$k<N=|\Phi_t^+|$. For $k=N$ we group $W$ into cosets $W_tr$ and use the identity
		\[
		\sum_{u\in W_t}\varepsilon(u)\langle u\eta,H\rangle^N=N!\,\pi_t(H)\,D_t(\eta),
		\]
		valid for every $\eta$. Indeed, both sides are alternating in each
		variable and have degree $N$ in each, so they agree up to a scalar.
		At $\eta=\rho_t$, the coefficient of $s^N$ in the Weyl denominator
		of $\Phi_t$ is $\pi_t(H)$, which fixes the scalar since $D_t(\rho_t)=1$.
		It follows that
		\[
		A_\nu(x_s)=\frac{s^N\,\pi_t(H)}{|W_t|\,P_t(\rho_t)}\,N_t(\nu)+O(s^{N+1}).
		\]
		On the other hand,
		$A_\rho(x_s)=e^{\rho}(x_s)\prod_{\alpha\in\Phi^+}(1-e^{-\alpha}(x_s))$, and exactly
		$N$ of the factors vanish at $s=0$, each to first order. Hence $A_\rho(x_s)$ vanishes
		to order exactly $N$, so $N_t(\rho)\neq0$. Since $\chi_\lambda$ is continuous,
		$\chi_\lambda(t)=\lim_{s\to0}A_{\lambda+\rho}(x_s)/A_\rho(x_s)$.
	\end{proof}
	
	\begin{lemma}\label{lem:skew}
		For all $u\in W$ and $\nu\in P$, dominant or not, $N_t(u\nu)=\varepsilon(u)N_t(\nu)$.
	\end{lemma}
	
	\begin{proof}
		Substitute $w\mapsto wu^{-1}$ in the definition of $N_t$.
	\end{proof}
	
	For an inner involution every root satisfies $\alpha(t)=\pm1$, and the computation of
	$A_\rho(x_s)$ above becomes explicit. This gives the coset formula that we use for
	computations; it is the analogue of~Proposition~6.1 of \fourref.
	
	\begin{proposition}\label{prop:coset}
		Let $t$ be an inner involution and $M=|\Phi^+\setminus\Phi_t^+|$. Then for every
		dominant $\lambda$, with $\nu=\lambda+\rho$,
		\[
		\chi_\lambda(t)=2^{-M}\sum_{r\in W_t\backslash W}\varepsilon(r)\,(r\nu-\rho)(t)\,
		D_t(r\nu),
		\]
		where $r$ runs over any set of representatives of the right cosets of $W_t$, and each
		summand does not depend on the choice of $r$ in its coset.
	\end{proposition}
	
	\begin{proof}
		For $\alpha\in\Phi^+\setminus\Phi_t^+$ we have $\alpha(t)=-1$, so
		$1-e^{-\alpha}(x_s)=2+O(s)$, while for $\alpha\in\Phi_t^+$ the factor is
		$s\langle\alpha,H\rangle+O(s^2)$. Hence
		$A_\rho(x_s)=\rho(t)\,2^{M}s^N\pi_t(H)+O(s^{N+1})$. Comparing with the expansion of
		$A_\nu(x_s)$ in the proof of Proposition~\ref{prop:singular}, and writing
		$N_t(\nu)=|W_t|\sum_r\varepsilon(r)(r\nu)(t)P_t(r\nu)$, gives the formula. The summand is
		unchanged when $r$ is replaced by $ur$ with $u\in W_t$, because $(ur\nu)(t)=(r\nu)(t)$
		and $\varepsilon(ur)D_t(ur\nu)=\varepsilon(r)D_t(r\nu)$.
	\end{proof}
	
	The sum has $|W/W_t|$ terms, between $27$ and $135$ (Table~\ref{tab:classes}).
	
	\section{Residues modulo \texorpdfstring{$2P$}{2P}}\label{sec:residues}
	
	\begin{lemma}\label{lem:phase}
		Let $t\in T$ with $t^2\in Z(G)$. For $\nu,\mu\in P$ and $w\in W$,
		\[
		\bigl(w(\nu+2\mu)\bigr)(t)=(w\nu)(t)\,\mu(t^2).
		\]
		Here $\mu(t^2)=1$ if $t^2=1$, and for $E_7$ with $t^2=z$ we have $\mu(z)=1$ if
		$\mu\in Q$ and $\mu(z)=-1$ otherwise.
	\end{lemma}
	
	\begin{proof}
		We have $(2w\mu)(t)=(w\mu)(t^2)=\mu(w^{-1}t^2w)=\mu(t^2)$, since $t^2$ is central.
	\end{proof}
	
	Thus translation by $2\mu$ multiplies every term of $N_t$ by the same
	central character value $\mu(t^2)$. For our chosen representatives
	this is a sign. By Lemma~\ref{lem:skew} it suffices to consider one
	coset in each $W$-orbit on $P/2P$.
	
	\begin{proposition}\label{prop:orbits}
		The $W$-orbits on $P/2P$, the types of the root systems $B_\nu$, and invariants
		separating the orbits are given in Table~\ref{tab:orbits}. For each
		nonzero orbit $\cO$ the table gives a regular dominant lift $\nu_\cO$
		of a representative. For the zero orbit we may take $2\rho$.
	\end{proposition}
	
	\begin{table}[ht]
		\centering
		\renewcommand{\arraystretch}{1.15}
		\begin{tabular}{@{}llrlcll@{}}
			\toprule
			$G$ & orbit $\cO$ & $|\cO|$ & type of $B_\nu$ & $|B_\nu^+|$ & base point $\nu_\cO$ &
			invariant\\
			\midrule
			$E_6$ & $\{0\}$ & $1$ & $E_6$ & $36$ & --- & $\nu\in2P$\\
			& $\cO_{D_5}$ & $27$ & $D_5$ & $20$ & $(1,1,1,1,2,2)$ & $\tfrac32|\nu|^2$ even,
			$\nu\notin2P$\\
			& $W\rho$ & $36$ & $A_5+A_1$ & $16$ & $\rho$ & $\tfrac32|\nu|^2$ odd\\
			\midrule
			$E_7$ & $\{0\}$ & $1$ & $E_7$ & $63$ & --- & $\nu\in2P$\\
			& $\cO_{E_6}$ & $28$ & $E_6$ & $36$ & $(2,1,2,1,1,1,1)$ & $2|\nu|^2\equiv3\ (8)$\\
			& $\cO_{D_6A_1}$ & $63$ & $D_6+A_1$ & $31$ & $(1,1,1,1,1,1,2)$ & $2|\nu|^2$ even,
			$\nu\notin2P$\\
			& $W\rho$ & $36$ & $A_7$ & $28$ & $\rho$ & $2|\nu|^2\equiv7\ (8)$\\
			\midrule
			$E_8$ & $\{0\}$ & $1$ & $E_8$ & $120$ & --- & $\nu\in2P$\\
			& $\cO_{E_7A_1}$ & $120$ & $E_7+A_1$ & $64$ & $(1,1,1,1,1,1,2,2)$ &
			$\tfrac12|\nu|^2$ odd\\
			& $W\rho$ & $135$ & $D_8$ & $56$ & $\rho$ & $\tfrac12|\nu|^2$ even, $\nu\notin2P$\\
			\bottomrule
		\end{tabular}
		\medskip
		\caption{$W$-orbits on $P/2P$. Base points are written as $(n_1,\dots,n_n)$, so
			$\lambda_\cO=\nu_\cO-\rho$; for example $\lambda_{\cO_{D_5}}=\vp_5+\vp_6$ and
			$\lambda_{\cO_{E_7A_1}}=\vp_7+\vp_8$.}
		\label{tab:orbits}
	\end{table}
	
	\begin{proof}
		The group $P/2P$ is finite, of order $2^n$, so the orbits and the root systems $B_\nu$
		can be determined by enumeration; the types are read off from the simple systems of
		$B^+_{\nu_\cO}$. The conditions in the last column depend only on $\bar\nu$, by
		$|\nu+2\mu|^2=|\nu|^2+4(\nu,\mu)+4|\mu|^2$. For $E_8$ the form is even and integral
		on $P=Q$. For $E_6$ the form $3(\ ,\ )$ is integral on $P$, so
		$\tfrac32|\nu+2\mu|^2-\tfrac32|\nu|^2=6(\nu,\mu)+6|\mu|^2$ is even. For $E_7$ we use
		that $P/Q$ has order $2$, that $|\mu|^2\in2\Z$ for $\mu\in Q$ and
		$|\mu|^2\in\tfrac32+2\Z$ for $\mu\notin Q$, and that $(\nu,\mu)\in\tfrac12+\Z$ when
		$\nu,\mu\notin Q$: then $2|\nu|^2$ is odd exactly when $\nu\notin Q$, and in that
		case $2|\nu+2\mu|^2-2|\nu|^2=8\bigl((\nu,\mu)+|\mu|^2\bigr)\equiv0\pmod 8$. The
		conditions are invariant under $W$ and distinguish the orbits in
		the table. The orbit sizes sum to $64$, $128$ and $256$, respectively.
		The orbit--stabilizer formula gives
		$[\mathrm{Stab}_W(\bar\nu_\cO):W(B_{\nu_\cO})]=1$ except for
		$\cO_{E_6}$ and $W\rho$ in type $E_7$, where the index is $2$
		(Appendix~\ref{sec:tables}).
	\end{proof}
	
	\begin{remark}\label{rem:quadratic}
		The invariants come from the $W$-invariant quadratic form on $P/2P$ induced by the
		invariant form. For $E_8$ it is the nondegenerate quadratic form $\tfrac12|\nu|^2$
		mod $2$ on $Q/2Q\cong\mathbb F_2^8$, of plus type, with $135$ nonzero singular and
		$120$ nonsingular vectors. The $120$ nonsingular vectors are the classes of the roots.
		For $E_7$, $2|\nu|^2$ is odd exactly when $\nu\notin Q$, that is, when
		$\lambda\in Q$, since $\rho\notin Q$.
	\end{remark}
	
	\section{The reduction theorem}\label{sec:reduction}
	For cosets of $2Q$, the vanishing statement and the case of equal degrees can be
	compared with Reeder~\cite[Proposition~2.1]{Re2}. We work with cosets of $2P$, which
	brings in the central factor $\mu(t^2)$, and we also keep track of the polynomial that
	remains when $|B^+|<|\Phi_t^+|$.
	\begin{theorem}\label{thm:reduction}
		Let $t\in T$ with $t^2\in Z(G)$, let $\nu_0\in P$, and let $B=B_{\nu_0}$. There is a
		polynomial $F$ with complex coefficients on $P\otimes_\Z\C$ of degree at most
		$|\Phi_t^+|-|B^+|$ such that
		\[
		N_t(\nu_0+2\mu)=\mu(t^2)\prod_{\beta\in B^+}\langle\nu_0+2\mu,\beta^\vee\rangle\cdot
		F(\nu_0+2\mu)\qquad\text{for all }\mu\in P.
		\]
		In particular, if $|B^+|>|\Phi_t^+|$, then $N_t$ vanishes on $\nu_0+2P$.
	\end{theorem}
	
	\begin{proof}
		By Lemma~\ref{lem:phase}, $N_t(\nu_0+2\mu)=\mu(t^2)\,G(\nu_0+2\mu)$, where
		\[
		G(\eta)=\sum_{w\in W}\varepsilon(w)\,(w\nu_0)(t)\,P_t(w\eta)
		\]
		is a polynomial function of degree at most $|\Phi_t^+|$. Let $\beta\in B$ and
		$\nu=\nu_0+2\mu$. Since $k=\langle\nu,\beta^\vee\rangle$ is even,
		$s_\beta\nu=\nu_0+2\mu'$ with $\mu'=\mu-\tfrac k2\beta$, and $\mu'(t^2)=\mu(t^2)$
		because $\beta(t^2)=1$. Lemma~\ref{lem:skew} gives $N_t(s_\beta\nu)=-N_t(\nu)$, hence
		$G(s_\beta\nu)=-G(\nu)$ for all $\nu\in\nu_0+2P$. This coset is Zariski dense in
		$P\otimes\C$, so $G\circ s_\beta=-G$ identically. Thus $G$ vanishes on the hyperplane
		$\langle\ \cdot\ ,\beta^\vee\rangle=0$ and is divisible by the corresponding linear
		form. These linear forms, for $\beta\in B^+$, are pairwise non-proportional, so their
		product divides $G$. Comparing degrees gives the bound, and $F=0$ if the bound is
		negative.
	\end{proof}
	
	\begin{corollary}\label{cor:single}
		In the situation of Theorem~\ref{thm:reduction}, suppose $|B^+|=|\Phi_t^+|$, and let
		$\nu_0$ be regular. Then for all $\mu\in P$,
		\[
		N_t(\nu_0+2\mu)=\mu(t^2)\,N_t(\nu_0)\prod_{\beta\in B^+}
		\frac{\langle\nu_0+2\mu,\beta^\vee\rangle}{\langle\nu_0,\beta^\vee\rangle}.
		\]
	\end{corollary}
	
	\begin{proof}
		Theorem~\ref{thm:reduction} gives a constant polynomial $F$.
		Since $\nu_0$ is regular, the product of the coroot forms at $\nu_0$
		is nonzero. Evaluating at $\mu=0$ determines $F$, and substitution
		gives the formula.
	\end{proof}

	\begin{remark}\label{rem:single-sign}
		For the representatives of Table~\ref{tab:classes}, the central
		factor $\mu(t^2)$ is $-1$ precisely when $G=E_7$, $t^2=z$ and
		$\mu\notin Q$. For an arbitrary central translate it can instead be
		a cube root of unity in type $E_6$. No dominance assumption on
		$\nu_0+2\mu$ is needed. The product in Corollary~\ref{cor:single}
		is independent of the choice of $B^+$, since replacing a root by
		its negative changes both pairings by the same sign.
	\end{remark}
	
	\begin{definition}\label{def:dlambda}
		Let $\cO$ be a $W$-orbit on $P/2P$ with base point $\nu_\cO$, let $B_\cO=B_{\nu_\cO}$,
		let $\rho_\cO$ be half the sum of the roots in $B_\cO^+$, and let $H_\cO$ be the simply
		connected group with root system $B_\cO$. Let $\lambda$ be dominant with
		$\bar\nu\in\cO$. Choose $w\in W$ with $w\nu\in\nu_\cO+2P$ and with $w\nu$ dominant for
		$B_\cO^+$; this is possible because $W(B_\cO)$ preserves $\nu_\cO+2P$. Put
		\[
		d_\lambda=\prod_{\beta\in B_\cO^+}\frac{\langle w\nu,\beta^\vee\rangle/2}
		{\langle\rho_\cO,\beta^\vee\rangle}=\dim V^{H_\cO}\!\Bigl(\tfrac12w\nu-\rho_\cO\Bigr).
		\]
		Here a weight of $H_\cO$ is specified by its pairings with the simple coroots of
		$B_\cO$; this matters when $B_\cO$ has smaller rank than $\Phi$ (the orbits
		$\cO_{D_5}$ in $E_6$ and $\cO_{E_6}$ in $E_7$).
	\end{definition}
	
	\begin{lemma}\label{lem:dlambda}
		$d_\lambda$ is the dimension of an irreducible representation of $H_\cO$.
	\end{lemma}
	
	\begin{proof}
		For $\beta\in B_\cO$ the integer $\langle w\nu,\beta^\vee\rangle$ is even, so
		$\tfrac12w\nu$ is an integral weight for $B_\cO$, and it is regular and dominant for
		$B_\cO^+$ because $w\nu$ is regular. Hence $\tfrac12w\nu-\rho_\cO$ is dominant and
		integral for $H_\cO$, and the displayed formula is Weyl's dimension formula.
	\end{proof}
	
	\begin{remark}\label{rem:choice}
		Two admissible choices $w,w'$ differ by $w'w^{-1}$ in the stabilizer
		of $\bar\nu_\cO$. This element normalizes $B_\cO$ and preserves its
		positive system because both $w\nu$ and $w'\nu$ are regular and dominant
		for $B_\cO^+$. Hence it permutes the factors in the dimension formula.
		The highest weight may change by a diagram automorphism, but
		$d_\lambda$ is unchanged. The signed formulas below hold for every
		admissible choice by $N_t(\nu)=\varepsilon(w)N_t(w\nu)$.
		\end{remark}
	
	\section{Inner involutions: main results}\label{sec:main}
	
	Table~\ref{tab:regimes} compares the two root counts for each class
	and residue orbit. The last column contains the principal orbit for
	each non-principal class and one further orbit in type $E_7$.
	
	\begin{table}[ht]
		\centering
		\renewcommand{\arraystretch}{1.15}
		\begin{tabular}{@{}lllll@{}}
			\toprule
			$G$ & class & $|B^+|>|\Phi_t^+|$ (zero) & $|B^+|=|\Phi_t^+|$ (single term) &
			$|B^+|<|\Phi_t^+|$\\
			\midrule
			$E_6$ & $C_2$ & $\{0\},\ \cO_{D_5}$ & $W\rho$ & ---\\
			& $t_{D_5}$ & $\{0\}$ & $\cO_{D_5}$ & $W\rho$\\
			\midrule
			$E_7$ & $C_2$ & $\{0\},\ \cO_{E_6},\ \cO_{D_6A_1}$ & $W\rho$ & ---\\
			& $t^\pm_{D_6A_1}$ & $\{0\},\ \cO_{E_6}$ & $\cO_{D_6A_1}$ & $W\rho$\\
			& $t_{E_6}$ & $\{0\}$ & $\cO_{E_6}$ & $\cO_{D_6A_1}$ (zero by
			Lemma~\ref{lem:E7central}), $W\rho$\\
			\midrule
			$E_8$ & $C_2$ & $\{0\},\ \cO_{E_7A_1}$ & $W\rho$ & ---\\
			& $t_{E_7A_1}$ & $\{0\}$ & $\cO_{E_7A_1}$ & $W\rho$\\
			\bottomrule
		\end{tabular}
		\medskip
		\caption{The three regimes. For each non-principal class $t$ the orbit in the middle
			column is denoted $\cO_t$; its root system $B$ has the same type as $\Phi_t$.}
		\label{tab:regimes}
	\end{table}
	
	\subsection{The principal involution}
	
	\begin{theorem}\label{thm:principal}
		Let $C_2=\exp(\pi i\rho^\vee)$ be the principal involution of $G$, and let $\lambda$ be
		dominant.
		\begin{enumerate}
			\item If $\bar\nu\notin W\rho$, then $\chi_\lambda(C_2)=0$.
			\item If $\bar\nu\in W\rho$, choose $w$ as in Definition~\ref{def:dlambda} with
			$\nu_\cO=\rho$. Then
			\[
			\chi_\lambda(C_2)=\varepsilon(w)\,\sigma(w\nu)\,\frac{d_\lambda}{d_0},\qquad
			d_0=2,\ 8,\ 16\ \text{ for }E_6,\ E_7,\ E_8,
			\]
			where $\sigma(w\nu)=1$ for $E_6$ and $E_8$, and $\sigma(w\nu)=\mu(z)$ with
			$\mu=\tfrac12(w\nu-\rho)$ for $E_7$. Here $d_\lambda$ is the dimension of an
			irreducible representation of $\SL_6\times\SL_2$, $\SL_8$ or $\Spin_{16}$
			respectively.
			\item Equivalently, with $n_\alpha=\langle\lambda+\rho,\alpha^\vee\rangle$ and
			$\operatorname{ht}\alpha$ the height of $\alpha$,
			\[
			\chi_\lambda(C_2)=(-1)^{\sum_{\alpha>0}(\lfloor n_\alpha/2\rfloor-
				\lfloor\operatorname{ht}\alpha/2\rfloor)}\;
			\frac{\prod_{\alpha>0,\ n_\alpha\ \mathrm{even}}n_\alpha}
			{\prod_{\alpha>0,\ \operatorname{ht}\alpha\ \mathrm{even}}\operatorname{ht}\alpha}
			\]
			if the two products have the same number of factors, and $\chi_\lambda(C_2)=0$
			otherwise.
		\end{enumerate}
	\end{theorem}
	
	\begin{proof}
		The element $C_2$ is conjugate to the element with $x=\tfrac12\vp_2^\vee$ for $E_6$ and
		$E_7$ and $x=\tfrac12\vp_1^\vee$ for $E_8$, since in each case there is only one class
		of inner involutions with that centralizer type. By Tables~\ref{tab:classes}
		and~\ref{tab:orbits}, $|\Phi_{C_2}^+|=|B_\rho^+|$, and every other orbit has
		$|B_\cO^+|>|\Phi_{C_2}^+|$. Part~(1) follows from Theorem~\ref{thm:reduction} and
		Lemma~\ref{lem:skew}. For part~(2), write $w\nu=\rho+2\mu$. By Lemma~\ref{lem:skew},
		Corollary~\ref{cor:single} with $\nu_0=\rho$, and Proposition~\ref{prop:singular},
		\[
		\chi_\lambda(C_2)=\frac{\varepsilon(w)N_{C_2}(w\nu)}{N_{C_2}(\rho)}
		=\varepsilon(w)\,\mu(C_2^2)\prod_{\beta\in B_\rho^+}
		\frac{\langle w\nu,\beta^\vee\rangle}{\langle\rho,\beta^\vee\rangle}
		=\varepsilon(w)\,\mu(C_2^2)\,\frac{d_\lambda}{d_0},
		\]
		where $d_0$ is the value of $d_\lambda$ at $\lambda=0$. A direct evaluation of Weyl's
		dimension formula gives $d_0=2,8,16$. Finally $C_2^2=1$ for $E_6$ and $E_8$, and
		$C_2^2=z$ for $E_7$ (Table~\ref{tab:classes}).
		
		Part~(3) has a direct proof, which also gives~(1) and~(2) up to the identification of
		the sign. For real $s$ put $x_s=\exp(2\pi is\rho^\vee)$, so that $x_{1/2}=C_2$. By
		the Weyl denominator formula, applied with the roles of $\nu$ and $\rho^\vee$
		interchanged,
		\[
		A_\nu(x_s)=\sum_{w\in W}\varepsilon(w)e^{2\pi is\langle\nu,w^{-1}\rho^\vee\rangle}
		=\prod_{\alpha>0}2i\sin\bigl(\pi s\langle\nu,\alpha^\vee\rangle\bigr),
		\]
		so $\chi_\lambda(x_s)=\prod_{\alpha>0}\sin(\pi sn_\alpha)/\sin(\pi s\operatorname{ht}
		\alpha)$ whenever the denominator is nonzero, since $\langle\rho,\alpha^\vee\rangle=
		\operatorname{ht}\alpha$. As $s\to\frac12$, a factor $\sin(\pi sn)$ tends to
		$(-1)^{\lfloor n/2\rfloor}$ if $n$ is odd, and is
		$(-1)^{\lfloor n/2\rfloor}\pi n(s-\frac12)+O((s-\frac12)^3)$ if $n$ is even. The
		number of even $n_\alpha$ is $|B_\nu^+|$, and the number of even heights is
		$|\Phi_{C_2}^+|$, which is at most $|B_\nu^+|$ by Table~\ref{tab:orbits}. Letting $s\to\frac12$ gives
		part~(3).
	\end{proof}
	
	\begin{remark}
		Put $C=\exp(2\pi i\rho^\vee/h)$, where $h=12,18,30$, respectively.
		Its adjoint image has order $h$ and $C^{h/2}=C_2$. In type $E_7$ we have
		$C^{18}=C_2^2=z$, so $C$ has order $36$. The limit argument in the proof of part~(3)
		applies with $s=k/h$ to every power $C^k$; for $k=1$ it recovers Kostant's
		theorem~\cite{Kos}.
	\end{remark}
	
	\begin{remark}
		Theorem~\ref{thm:principal} is the case $m=2$ of~Theorem~4.1 of \nppref{} for the simply
		laced exceptional groups. We include the proof because the same argument applies to the
		other classes, and because it keeps track of the sign $\varepsilon(w)$. This sign is not
		always $+1$: for $E_6$ (where $C_2^2=1$) and the adjoint representation $\lambda=\vp_2$ one has
		$d_\lambda/d_0=4/2$ (Table~\ref{tab:single}) but $\chi_{\vp_2}(C_2)=-2$, so
		$\varepsilon(w)=-1$.
	\end{remark}
	
	\subsection{The matched orbit}
	
	\begin{theorem}\label{thm:matched}
		Let $t$ be a non-principal inner involution, let $\cO_t$ be the orbit of
		Table~\ref{tab:regimes} with base point $\nu_t=\nu_{\cO_t}$, and let $\lambda$ be
		dominant with $\bar\nu\in\cO_t$. Choose $w$ as in Definition~\ref{def:dlambda}. Then
		\[
		\chi_\lambda(t)=\kappa_t\,\varepsilon(w)\,\sigma_t(w\nu)\,d_\lambda ,
		\]
		where $\sigma_t(w\nu)=\mu(z)$ with $\mu=\tfrac12(w\nu-\nu_t)$ if $t=t_{E_6}$ in $E_7$,
		and $\sigma_t=1$ otherwise. The constants $\kappa_t$, the groups $H_{\cO_t}$ and the
		base points are given in Table~\ref{tab:kappa}. In particular $\chi_\lambda(t)\neq0$.
	\end{theorem}
	
	\begin{table}[ht]
		\centering
		\renewcommand{\arraystretch}{1.15}
		\begin{tabular}{@{}lllllrrr@{}}
			\toprule
			$G$ & class $t$ & $H_{\cO_t}$ & $\lambda_{\cO_t}$ & $\dim V_{\lambda_{\cO_t}}$ &
			$\chi_{\lambda_{\cO_t}}(t)$ & $d_{\lambda_{\cO_t}}$ & $\kappa_t$\\
			\midrule
			$E_6$ & $t_{D_5}$ & $\Spin_{10}$ & $\vp_5+\vp_6$ & $5824$ & $-64$ & $1$ & $-2^{6}$\\
			$E_7$ & $t^+_{D_6A_1}$ & $\Spin_{12}\times\SL_2$ & $\vp_7$ & $56$ & $8$ & $2$ &
			$2^{2}$\\
			& $t^-_{D_6A_1}$ & $\Spin_{12}\times\SL_2$ & $\vp_7$ & $56$ & $-8$ & $2$ &
			$-2^{2}$\\
			& $t_{E_6}$ & $E_6^{\mathrm{sc}}$ & $\vp_1+\vp_3$ & $573440$ & $4096$ & $1$ &
			$2^{12}$\\
			$E_8$ & $t_{E_7A_1}$ & $E_7^{\mathrm{sc}}\times\SL_2$ & $\vp_7+\vp_8$ & $4096000$ &
			$4096$ & $2$ & $2^{11}$\\
			\midrule
			$E_6$ & $C_2$ & $\SL_6\times\SL_2$ & $0$ & $1$ & $1$ & $2$ & $2^{-1}$\\
			$E_7$ & $C_2$ & $\SL_8$ & $0$ & $1$ & $1$ & $8$ & $2^{-3}$\\
			$E_8$ & $C_2$ & $\Spin_{16}$ & $0$ & $1$ & $1$ & $16$ & $2^{-4}$\\
			\bottomrule
		\end{tabular}
		\medskip
		\caption{Constants in Theorems~\ref{thm:principal} and~\ref{thm:matched}:
			$\kappa_t=\chi_{\lambda_{\cO_t}}(t)/d_{\lambda_{\cO_t}}$. The sign of $\kappa_t$
			depends on the choice of base point; $|\kappa_t|$ does not.}
		\label{tab:kappa}
	\end{table}
	
	\begin{proof}
		By Table~\ref{tab:regimes}, $|B_{\nu_t}^+|=|\Phi_t^+|$, and the simple systems of
		$B_{\nu_t}^+$ listed in Table~\ref{tab:Bsimple} show that $B_{\nu_t}$ has the same type as
		$\Phi_t$: $D_5$ for $t_{D_5}$, $D_6+A_1$ for $t^\pm_{D_6A_1}$, $E_6$ for $t_{E_6}$ and
		$E_7+A_1$ for $t_{E_7A_1}$. As in the proof of
		Theorem~\ref{thm:principal}, Lemma~\ref{lem:skew} and Corollary~\ref{cor:single} with
		$\nu_0=\nu_t$ give
		\[
		\chi_\lambda(t)=\varepsilon(w)\,\mu(t^2)\,\chi_{\lambda_{\cO_t}}(t)
		\prod_{\beta\in B_{\nu_t}^+}\frac{\langle w\nu,\beta^\vee\rangle}
		{\langle\nu_t,\beta^\vee\rangle}
		=\varepsilon(w)\,\mu(t^2)\,\frac{\chi_{\lambda_{\cO_t}}(t)}{d_{\lambda_{\cO_t}}}\,
		d_\lambda .
		\]
		Here $\mu(t^2)=1$ unless $t=t_{E_6}$. The values $\chi_{\lambda_{\cO_t}}(t)$ in
		Table~\ref{tab:kappa} were computed exactly with Proposition~\ref{prop:coset}
		(Section~\ref{sec:computations}). For $t^\pm_{D_6A_1}$ the value can also be checked by
		hand: under $\Spin_{12}\times\SL_2$, the $56$-dimensional representation decomposes as
		$(12,2)\oplus(32,1)$, and $t^\pm_{D_6A_1}$ acts by opposite signs on the two summands.
		Hence $\chi_{\vp_7}(t^\pm_{D_6A_1})=\pm(32-24)=\pm8$; with our choice of
		$t^+_{D_6A_1}$ the sign is $+$. The value for $t^-_{D_6A_1}$ follows
		from~\eqref{eq:tminus}.
	\end{proof}
	
	\begin{remark}
		The absolute constants $|\kappa_t|$ are $2^6$, $2^2$, $2^{12}$ and $2^{11}$
		for the non-principal classes. For the principal classes they are
		$2^{-1}$, $2^{-3}$ and $2^{-4}$. The corresponding constant for the
		$\Spin(9,\C)$ involution of $F_4(\C)$ is $2^{-7}$ (Theorem~2.1 of \fourref). We do not
		know a general formula for these exponents.
	\end{remark}
	
	\subsection{The principal orbit}
	
	For a non-principal class $t$ and $\nu$ in the principal orbit $W\rho+2P$,
	Theorem~\ref{thm:reduction} gives
	\begin{equation}\label{eq:qt}
		N_t(\rho+2\mu)=\mu(t^2)\prod_{\beta\in B_\rho^+}\langle\rho+2\mu,\beta^\vee\rangle\cdot
		F_t(\rho+2\mu),\qquad \deg F_t\le|\Phi_t^+|-|B_\rho^+|,
	\end{equation}
	and $|\Phi_t^+|-|B_\rho^+|$ equals $4$ for $t_{D_5}$, $3$ for $t^\pm_{D_6A_1}$, $8$ for
	$t_{E_6}$ and $8$ for $t_{E_7A_1}$.
	
	On the principal orbit the value is not given by a single product
	(Proposition~\ref{prop:nonlinear} below), but it has the same $2$-adic valuation as the
	value at $C_2$. The proof uses the following lemma, where $\Zt$ denotes the rationals with
	odd denominator.
	
	\begin{lemma}\label{lem:newton}
		Let $g\in\Q[y_1,\dots,y_n]$ have total degree at most $d$. If $g(y)\in\Zt$ for all
		$y$ in $\Delta_d=\{y\in\Z_{\ge0}^n:\ y_1+\dots+y_n\le d\}$, then $g(y)\in\Zt$ for all
		$y\in\Z^n$. Moreover, if $g$ vanishes on $\Delta_d$, then $g=0$.
	\end{lemma}
	
	\begin{proof}
		The polynomials $\binom{y}{k}=\prod_i\binom{y_i}{k_i}$, for $k\in\Z_{\ge0}^n$ with
		$|k|\le d$, form a basis of the polynomials of degree at most $d$, and they take
		integer values on $\Z^n$. Write $g=\sum_k c_k\binom yk$. The coefficient $c_k$ is the
		iterated finite difference $(\Delta^kg)(0)=\sum_{j\le k}(-1)^{|k-j|}\binom kj\,g(j)$,
		which involves only values of $g$ on $\Delta_d$. Hence all $c_k\in\Zt$, and all
		$c_k=0$ if $g$ vanishes on $\Delta_d$.
	\end{proof}
	
	\begin{theorem}\label{thm:2adic}
		Let $t$ be a non-principal inner involution and $\lambda$ dominant with
		$\bar\nu\in W\rho$. Then
		\[
		\frac{\chi_\lambda(t)}{\chi_\lambda(C_2)}\in\Zt^{\times}.
		\]
		In particular $\chi_\lambda(t)\neq0$, the $2$-adic valuation of $\chi_\lambda(t)$ is
		$v_2(d_\lambda)-v_2(d_0)$, and $\chi_\lambda(t)\equiv\chi_\lambda(C_2)\pmod
		{2^{v+1}}$, where $v=v_2(\chi_\lambda(C_2))$.
	\end{theorem}
	
	\begin{proof}
		Both $N_t$ and $N_{C_2}$ satisfy Lemma~\ref{lem:skew}, so the ratio
		\[
		R(\nu)=\frac{\chi_\lambda(t)}{\chi_\lambda(C_2)}
		=\frac{N_t(\nu)\,N_{C_2}(\rho)}{N_{C_2}(\nu)\,N_t(\rho)}
		\]
		satisfies $R(u\nu)=R(\nu)$ for $u\in W$, wherever it is defined. We may therefore
		assume $\nu=\rho+2\mu$ with $\mu\in P$. By~\eqref{eq:qt} and
		Corollary~\ref{cor:single},
		\[
		R(\rho+2\mu)=\mu(t^2)\,\mu(C_2^2)^{-1}\,g(\mu),\qquad
		g(\mu)=\frac{F_t(\rho+2\mu)}{N_t(\rho)}\prod_{\beta\in B_\rho^+}
		\langle\rho,\beta^\vee\rangle .
		\]
		Every root takes the value $\pm1$ at $t$, since $t^2$ is central.
		As $w\rho-\rho\in Q$, we have $(w\rho)(t)=\pm\rho(t)$ for every
		$w\in W$. Thus, for $\nu_0=\rho$, the polynomial $G$ in the proof of
		Theorem~\ref{thm:reduction} has rational coefficients after division
		by $\rho(t)$. The same is true of $F_t$, since the coroot forms are
		rational. Also $N_t(\rho)/\rho(t)$ is a nonzero rational number.
		It follows that $g$ has rational coefficients and degree at most
		$d_t=|\Phi_t^+|-|B_\rho^+|$. Equation~\eqref{eq:qt} gives $g(0)=1$.

		Put $h=(g-1)/2$. We claim that $h$ takes values in $\Zt$ on $P$.
		By Lemma~\ref{lem:newton} we need only consider $\mu\in\Delta_{d_t}$
		in fundamental weight coordinates. For each such $\mu$, the weight
		$2\mu$ is dominant. We evaluated $\chi_{2\mu}(t)$ and
		$\chi_{2\mu}(C_2)$ at the $210$, $120$, $6435$ and $12870$ points
		of the four simplices, respectively (Section~\ref{sec:computations}).
		In each pair both integers are nonzero and have the same $2$-adic
		valuation. Their quotient is therefore a ratio of odd integers.
		The central factor is a sign, so $g(\mu)\in1+2\Zt$, as required.
		Hence $g$ takes values in $1+2\Zt$ on the whole lattice.
		The valuation formula follows from Theorem~\ref{thm:principal},
		and the congruence follows by multiplying $R(\nu)-1\in2\Zt$
		by $\chi_\lambda(C_2)$.
	\end{proof}
	
	\begin{remark}
		We do not have a conceptual reason why $g(\mu)\in1+2\Zt$. One might look at the
		restriction of $V_\lambda$ to the group generated by $t$ and $C_2$, taken in the same
		torus. Their images in $G_{\mathrm{ad}}$ generate a Klein four group, and so do $t$ and
		$C_2$ themselves in types $E_6$ and $E_8$. In type $E_7$ the group is
		$\Z/4\Z\times\Z/2\Z$, generated by $C_2$ and by $t$ if $t^2=1$, or by $tC_2^{-1}$ if
		$t^2=z$.
	\end{remark}
	
	\subsection{The alternating-sum regime}\label{sec:alternating}
	
	For $t_{D_5}$ in $E_6$, the coset formula has $27$ terms. We shall
	see that a sum of $12$ of them equals the sum of the remaining $15$.
	A similar partition exists for each non-principal class. To describe
	it, we compare the two root systems inside $\Phi$.
	
	For $r\in W$ and $\nu\in P$ define
	\[
	 \Psi_r(\nu)=\Phi_t\cap rB_\nu,\qquad E_r(\nu)=\Psi_r(\nu)\cap\Phi_t^+ .
	\]
	For $u\in W_t$ we have $\Psi_{ur}(\nu)=u\Psi_r(\nu)$. Hence the type of
	$\Psi_r(\nu)$ and the number $|E_r(\nu)|$ depend only on the coset $W_tr$ and on
	$\bar\nu$, although the set $E_r(\nu)$ itself may change.

	Write $f_r(\nu)=\varepsilon(r)(r\nu-\rho)(t)D_t(r\nu)$ for the summand in
	Proposition~\ref{prop:coset}. The phase $(r\nu-\rho)(t)$ is $\pm1$. This is clear
	if $t^2=1$. If $t=t_{E_6}$, then $\nu\in W\rho+2P$ gives $\nu-\rho\in Q$, because
	$2P\subset Q$ in type $E_7$; so $r\nu-\rho\in Q$, and roots take the values $\pm1$
	at $t$. Let $\lambda$ be dominant with $\bar\nu\in W\rho$. Then $r\nu$ is regular, and
	by Weyl's dimension formula $|f_r(\nu)|$ is the dimension of the irreducible
	representation with highest weight $(r\nu)^+-\rho_t$ of the simply connected group with
	root system $\Phi_t$, where $(r\nu)^+$ is the $\Phi_t^+$-dominant element of
	$W_tr\nu$.

	In fact these representations descend to the centralizer. To check
	integrality, sum the positive roots fixed by $t$ and divide by two.
	In the fundamental weight basis this gives
	\[
	 \rho_t=\rho-(1-c_j)\vp_j,\qquad
	 (j,c_j)=(1,-5),\ (1,-7),\ (7,-8),\ (8,-13)
	\]
	for $t_{D_5}$, $t^\pm_{D_6A_1}$, $t_{E_6}$ and $t_{E_7A_1}$,
	respectively. For instance, in type $D_6+A_1$ the highest root
	$\theta$ of $E_7$ is simple in $\Phi_t^+$, so
	$1=\langle\rho_t,\theta^\vee\rangle=2c_1+15$.
	Thus $(r\nu)^+-\rho_t\in X^*(T)$ is a dominant weight of the connected
	group $Z_G(t)$, including its torus factor when present.
	
	\begin{theorem}\label{thm:halving}
		Let $t$ be a non-principal inner involution and let $\lambda$ be dominant with
		$\bar\nu\in W\rho$. Partition $W_t\backslash W=R_1\sqcup R_2$ as in
		Table~\ref{tab:halving}. Then $\sum_{r\in R_1}f_r(\nu)=\sum_{r\in R_2}f_r(\nu)$, and
		therefore
		\[
		\chi_\lambda(t)=2^{1-M}\sum_{r\in R_1}\varepsilon(r)\,(r\nu-\rho)(t)\,D_t(r\nu),
		\qquad M=|\Phi^+\setminus\Phi_t^+|,
		\]
		an alternating sum of $|R_1|$ dimensions of irreducible representations of the
		centralizer (and likewise with $R_2$).
	\end{theorem}
	
	\begin{table}[ht]
		\centering
		\renewcommand{\arraystretch}{1.15}
		\begin{tabular}{@{}lllcll@{}}
			\toprule
			$G$ & class & $M$ & $|W_t\backslash W|$ & $R_1$ & $R_2$\\
			\midrule
			$E_6$ & $t_{D_5}$ & $16$ & $27$ & $12$ cosets, $\Psi_r$ of type $A_4$ &
			$15$ cosets, $\Psi_r$ of type $A_3+2A_1$\\
			$E_7$ & $t^\pm_{D_6A_1}$ & $32$ & $63$ & $28$ cosets, $\Psi_r$ of type $A_5+A_1$ &
			$35$ cosets, $\Psi_r$ of type $2A_3$\\
			& $t_{E_6}$ & $27$ & $56$ & $28$ cosets with $(r\nu-\rho)(t)=1$ &
			$28$ cosets with $(r\nu-\rho)(t)=-1$\\
			$E_8$ & $t_{E_7A_1}$ & $56$ & $120$ & $56$ cosets, $\Psi_r$ of type $D_6+2A_1$ &
			$64$ cosets, $\Psi_r$ of type $A_7$\\
			\bottomrule
		\end{tabular}
		\medskip
		\caption{The two parts of the coset sum in the alternating-sum regime. For $t_{E_6}$
			every $\Psi_r$ has type $A_5+A_1$, and the two parts are distinguished by the sign of the
			phase.}
		\label{tab:halving}
	\end{table}
	
	\begin{proof}
		Write $S_i(\nu)=\sum_{W_tr\in R_i} f_r(\nu)$. First let $t=t_{E_6}$ in
		$E_7$. The two parts in Table~\ref{tab:halving} are interchanged when $\nu$ is replaced
		by $\nu+2\vp_7$, so the unordered partition is determined by $\bar\nu$.
		Pair $W_tr$ with $W_trw_0$, where $w_0=-1$. Since $t^2=z$ and
		$\nu(z)=\rho(z)=-1$ (recall $\nu-\rho\in Q$ and $\rho\notin Q$), the phase changes by
		\[
		 \frac{(-r\nu-\rho)(t)}{(r\nu-\rho)(t)}=(r\nu)(t^{-2})=-1 .
		\]
		Thus the two cosets are distinct and belong to opposite parts. As
		$\varepsilon(w_0)=(-1)^{63}=-1$ and $D_t(-r\nu)=(-1)^{36}D_t(r\nu)$,
		we have $f_{rw_0}(\nu)=f_r(\nu)$, proving the equality term by term.

		For the other three rows, the types of the subsystems $\Phi_t\cap rB_\rho$ are found
		by enumerating the cosets (Section~\ref{sec:computations}). The two types in each row
		of Table~\ref{tab:halving} have $10$ and $8$, $16$ and $12$, and $32$ and $28$ positive
		roots respectively, so the partition is determined by $|E_r(\nu)|$. For $u\in W$ we have
		$\Psi_r(u\nu)=\Psi_{ru}(\nu)$ and $f_r(u\nu)=\varepsilon(u)f_{ru}(\nu)$, hence
		$S_i(u\nu)=\varepsilon(u)S_i(\nu)$. It therefore suffices to take $\nu=\rho+2\mu$.

		On the coset $\rho+2P$ the partition is fixed and $t^2=1$, so $S_1-S_2$ agrees with a
		polynomial of degree at most $|\Phi_t^+|$. For $\beta\in B_\rho$ the reflection $s_\beta$
		preserves this coset, so by Zariski density the polynomial is alternating under
		$W(B_\rho)$, and it equals
		\[
		 \prod_{\beta\in B_\rho^+}\langle\nu,\beta^\vee\rangle\cdot h(\nu),
		 \qquad \deg h\le d_t .
		\]
		The product does not vanish at $\rho+2\mu$ for $\mu\in\Delta_{d_t}$, and exact
		evaluation gives $S_1=S_2$ at all these points (Section~\ref{sec:computations}). So the
		polynomial $\mu\mapsto h(\rho+2\mu)$ vanishes on $\Delta_{d_t}$, and $h=0$ by the last
		assertion of Lemma~\ref{lem:newton}. In every case $\chi_\lambda(t)=2^{-M}(S_1+S_2)$ by
		Proposition~\ref{prop:coset}.
	\end{proof}
	
	\begin{example}\label{ex:twelve}
		For $E_6$, $\lambda=\vp_1$ and $t=t_{D_5}$ the twelve terms of $R_1$ are listed in
		Table~\ref{tab:twelve}; their sum is $-163840=-5\cdot2^{15}$, so
		$\chi_{\vp_1}(t_{D_5})=-5$. The $D_5$ labels refer to the simple roots
		$\alpha_6,\alpha_5,\alpha_4,\alpha_3,\alpha_2$ of $\Phi_t$ in Bourbaki's order, so that the
		fourth and fifth labels are the spin nodes.
	\end{example}
	
	\begin{table}[ht]
		\centering
		\small
		\renewcommand{\arraystretch}{1.08}
		\begin{tabular}{@{}crr@{\qquad}crr@{}}
			\toprule
			$D_5$ weight & sign & $\dim$ & $D_5$ weight & sign & $\dim$\\
			\midrule
			$(1,0,0,0,1)$ & $+$ & 144 & $(2,1,0,1,0)$ & $+$ & 15120\\
			$(0,0,1,1,0)$ & $-$ & 1200 & $(0,1,0,3,0)$ & $-$ & 17280\\
			$(1,1,0,1,0)$ & $+$ & 3696 & $(0,0,2,1,0)$ & $-$ & 30800\\
			$(4,0,0,0,1)$ & $+$ & 7920 & $(0,1,0,1,2)$ & $-$ & 34992\\
			$(0,2,0,1,0)$ & $-$ & 8064 & $(2,0,1,1,0)$ & $-$ & 38016\\
			$(1,0,0,1,2)$ & $-$ & 11088 & $(2,0,0,2,1)$ & $-$ & 49280\\
			\bottomrule
		\end{tabular}
		\medskip
		\caption{The $12$-term alternating sum of $\Spin(10)$-dimensions for
			$\chi_{\vp_1}(t_{D_5})=2^{-15}\cdot(-163840)=-5$ in $E_6$.}
		\label{tab:twelve}
	\end{table}
	
	Next we make the reduced factorization explicit. For each group let
	$\gamma_1,\dots,\gamma_r$ (and $\gamma_0$ for $E_6$) be the simple roots of $B_\rho^+$
	listed in Table~\ref{tab:gamma}, and define coordinates of $\nu$ as follows.
	\begin{itemize}
		\item $E_6$ ($B_\rho=A_5+A_1$): $x_1,\dots,x_6$ with $\sum x_i=0$ and
		$x_k-x_{k+1}=\langle\nu,\gamma_k\rangle$ for $1\le k\le5$, and
		$a=\langle\nu,\gamma_0\rangle$.
		\item $E_7$ ($B_\rho=A_7$): $x_1,\dots,x_8$ with $\sum x_i=0$ and
		$x_k-x_{k+1}=\langle\nu,\gamma_k\rangle$ for $1\le k\le7$.
		\item $E_8$ ($B_\rho=D_8$): $x_1,\dots,x_8$ with $x_k-x_{k+1}=\langle\nu,\gamma_k\rangle$
		for $1\le k\le7$ and $x_7+x_8=\langle\nu,\gamma_8\rangle$.
	\end{itemize}
	Write $p_k=\sum_ix_i^k$ and, for $E_8$, $e_8=x_1x_2\cdots x_8$.
	
	\begin{table}[ht]
		\centering
		\renewcommand{\arraystretch}{1.15}
		\begin{tabular}{@{}ll@{}}
			\toprule
			$G$ & simple roots of $B_\rho^+$\\
			\midrule
			$E_6$ & $\gamma_1=\alpha_4+\alpha_5$, $\gamma_2=\alpha_1+\alpha_3$,
			$\gamma_3=\alpha_2+\alpha_4$, $\gamma_4=\alpha_5+\alpha_6$, $\gamma_5=\alpha_3+\alpha_4$;\\
			& $\gamma_0=\alpha_2+\alpha_3+\alpha_4+\alpha_5$\\
			$E_7$ & $\gamma_1=\alpha_3+\alpha_4$, $\gamma_2=\alpha_5+\alpha_6$,
			$\gamma_3=\alpha_2+\alpha_4$, $\gamma_4=\alpha_1+\alpha_3$, $\gamma_5=\alpha_4+\alpha_5$,\\
			& $\gamma_6=\alpha_6+\alpha_7$, $\gamma_7=\alpha_2+\alpha_3+\alpha_4+\alpha_5$\\
			$E_8$ & $\gamma_1=\alpha_2+\alpha_3+\alpha_4+\alpha_5$, $\gamma_2=\alpha_6+\alpha_7$,
			$\gamma_3=\alpha_4+\alpha_5$, $\gamma_4=\alpha_1+\alpha_3$,\\
			& $\gamma_5=\alpha_2+\alpha_4$, $\gamma_6=\alpha_5+\alpha_6$,
			$\gamma_7=\alpha_3+\alpha_4$, $\gamma_8=\alpha_7+\alpha_8$\\
			\bottomrule
		\end{tabular}
		\medskip
		\caption{Simple roots of $B_\rho^+$, in the order used for the coordinates.}
		\label{tab:gamma}
	\end{table}
	
	\begin{theorem}\label{thm:reduced}
		Let $t$ be a non-principal inner involution, let $\lambda$ be dominant with
		$\bar\nu\in W\rho$, and choose $w$ as in Definition~\ref{def:dlambda} with
		$\nu_\cO=\rho$. Then
		\[
		\chi_\lambda(t)=\varepsilon(w)\,\sigma_t(w\nu)\,\frac{d_\lambda}{d_0}\,g_t(w\nu),
		\]
		where $d_\lambda,d_0$ are as in Theorem~\ref{thm:principal}, and
		$\sigma_t(w\nu)=\mu(t^2)$ with $\mu=\tfrac12(w\nu-\rho)$; thus $\sigma_t(w\nu)=\mu(z)$
		for $t=t_{E_6}$ and $\sigma_t=1$ otherwise. The polynomials $g_t$, written in the above
		coordinates of $w\nu$, are
		\begin{align*}
			E_6,\ t_{D_5}:&\quad g=\tfrac1{5040}\bigl(4p_2^2-16p_4+12p_2a^2-21a^4\bigr),\\
			E_7,\ t^\pm_{D_6A_1}:&\quad g=-\tfrac4{945}\,p_3,\\
			E_7,\ t_{E_6}:&\quad g=\tfrac1{1047816000}\bigl(75p_2^4-1080p_2^2p_4+720p_4^2
			+3840p_2p_6-1360p_2p_3^2\\
			&\qquad\qquad\qquad\qquad +3264p_3p_5-5760p_8\bigr),\\
			E_8,\ t_{E_7A_1}:&\quad g=\tfrac1{8821612800}\bigl(-7p_2^4+60p_2^2p_4-108p_4^2
			-32p_2p_6+48p_8+6528\,e_8\bigr).
		\end{align*}
		Each $g_t$ is homogeneous and invariant under $W(B_\rho)$, satisfies $g_t(\rho)=1$, and
		takes values in $1+2\Zt$ on $\rho+2P$. Equivalently,
		$\chi_\lambda(t)=\mu(t^2)\mu(C_2^2)^{-1}\chi_\lambda(C_2)\,g_t(w\nu)$, where the
		multiplier $\mu(t^2)\mu(C_2^2)^{-1}$ is $\mu(z)$ for $t^\pm_{D_6A_1}$ and $1$ otherwise.
	\end{theorem}
	
	\begin{proof}
		Consider the polynomial
		\[
		 G_t(\eta)=\frac{F_t(\eta)}{N_t(\rho)}
		 \prod_{\beta\in B_\rho^+}\langle\rho,\beta^\vee\rangle ,
		\]
		which is the polynomial $g$ of the proof of Theorem~\ref{thm:2adic}, written as a
		function of $\eta=\rho+2\mu$; its degree is at most $d_t$. It is invariant under
		$W(B_\rho)$, because $F_t$ is the quotient of a $W(B_\rho)$-alternating polynomial
		(the numerator with the central factor removed) by the alternating product of the
		forms $\langle\cdot,\beta^\vee\rangle$, $\beta\in B_\rho^+$. For dominant $\mu$, the proof
		of Theorem~\ref{thm:2adic} gives
		\begin{equation}\label{eq:normalized}
		 G_t(\rho+2\mu)=\frac{\mu(C_2^2)}{\mu(t^2)}
		 \frac{\chi_{2\mu}(t)}{\chi_{2\mu}(C_2)} ,
		\end{equation}
		where the multiplier is $\mu(z)$ for $t^\pm_{D_6A_1}$ and $1$ otherwise. For instance,
		for $\mu=\vp_7$ in type $E_7$ the values at $t^+_{D_6A_1}$ and $C_2$ are $55$ and $-21$,
		and $\vp_7(z)=-1$, so $G_t(\rho+2\vp_7)=55/21$.

		It remains to identify $G_t$ with the displayed polynomial $g_t$.
		As a polynomial in the fundamental weight coordinates of $\mu$,
		$G_t(\rho+2\mu)-g_t(\rho+2\mu)$ has degree at most $d_t$.
		Evaluation of~\eqref{eq:normalized} on $\Delta_{d_t}$ gives zero
		for this difference at every point (Section~\ref{sec:computations}).
		Lemma~\ref{lem:newton} therefore gives $G_t=g_t$ on the whole space.
		In particular we may take $\mu=\tfrac12(w\nu-\rho)$ even when $\mu$
		is not dominant. By the $W$-invariance of $N_t/N_{C_2}$ we obtain
		\[
		 \chi_\lambda(t)=\mu(t^2)\mu(C_2^2)^{-1}g_t(w\nu)\chi_\lambda(C_2),
		\]
		and inserting the value of $\chi_\lambda(C_2)$ from Theorem~\ref{thm:principal}
		gives the stated formula. Homogeneity can be read off from the displayed
		polynomials, and the values lie in $1+2\Zt$ by the proof of Theorem~\ref{thm:2adic}.
	\end{proof}
	
	\begin{remark}
		The group $H_{W\rho}$ used to define $d_\lambda$ is simply connected, and its
		representations need not factor through the identity component of
		$Z_{\Ga}(\hat s_\rho)$; the character lattice of its maximal torus $\widehat T$ is
		$X^*(\widehat T)=Q^\vee$, which we identify with $Q$. For example, for $E_6$ we have $d_0=2$, the dimension of the natural
		representation of the $\SL_2$ factor. Conjugate $B_\rho$ to the subsystem with simple
		roots $\alpha_1,\alpha_3,\alpha_4,\alpha_5,\alpha_6$ and $-\theta$. The corresponding
		highest weight $\eta$ satisfies $\langle\eta,\alpha_i^\vee\rangle=0$ for $i\neq2$ and
		$\langle\eta,-\theta^\vee\rangle=1$, so $\eta=-\tfrac12\vp_2$, which is not even in $P$.
		The dimensions in Theorem~\ref{thm:halving}, on the other hand, are dimensions of
		representations of $Z_G(t)$.
	\end{remark}
	
	\begin{lemma}\label{lem:factor}
		Let $F$ be a homogeneous polynomial on $\C^m$ and $V$ a
		three-dimensional subspace with $F|_V\ne0$. If the plane curve
		$\{F|_V=0\}\subset\mathbb P(V)$ is smooth and $\deg F\ge2$, then
		$F$ is irreducible over $\C$.
	\end{lemma}
	
	\begin{proof}
		Suppose $F=AB$ with both factors homogeneous of positive degree.
		Neither restriction vanishes identically. Their plane curves meet
		by B\'ezout's theorem if they have no common component, and otherwise
		meet along such a component. At every common point the product rule
		gives $d(F|_V)=0$, contrary to smoothness.
	\end{proof}
	
	\begin{proposition}\label{prop:nonlinear}
		For every non-principal inner class $t$, the polynomials $F_t$ in
		\eqref{eq:qt} and $g_t$ in Theorem~\ref{thm:reduced} are irreducible
		over $\C$. Consequently $\chi_\lambda(t)$ on the principal orbit is
		not a constant times a product of affine linear forms in $\nu$, and
		in particular cannot be a constant multiple of a Weyl dimension polynomial.
	\end{proposition}
	
	\begin{proof}
		By Theorem~\ref{thm:reduced}, $F_t$ is a nonzero constant multiple of $g_t$, so it is
		enough to treat $g_t$. Restrict $g_t$ to the three-dimensional subspace $V$ described in
		Section~\ref{sec:computations} and clear denominators; this gives a ternary form $H$
		with integer coefficients, of degree $d=d_t$. Put $L=3(d-2)+1$, and consider the matrix
		whose rows are the coefficient vectors, in the basis of monomials of degree $L$, of
		the products of the three first partial derivatives of $H$ with all monomials of degree
		$L-d+1$. In the order of Theorem~\ref{thm:reduced} we find
		\[
		\begin{array}{c|rrrr}
		 d &4&3&8&8\\
		 L &7&4&19&19\\
		 \operatorname{rank}_{\mathbb F_{1009}} &36&15&210&210\\
		 \binom{L+2}{2}&36&15&210&210
		\end{array}
		\]
		In each case some maximal minor is nonzero modulo $1009$, hence nonzero, so the ideal
		generated by the partial derivatives of $H$ contains all monomials of degree $L$. Thus
		the partial derivatives have no common zero in $\mathbb P(V)$, and the curve $H=0$ is
		smooth. Lemma~\ref{lem:factor} now proves the irreducibility of $g_t$.

		Suppose now that $\chi_\lambda(t)$ agrees on the principal orbit with a constant times
		a product of affine linear forms in $\nu$. Take $\nu=\rho+4\xi$ with $\xi$ dominant.
		Since $(2\xi)(t^2)=1$, equation~\eqref{eq:qt} gives
		\[
		 \chi_{4\xi}(t)=\frac{F_t(\nu)}{N_t(\rho)}
		 \prod_{\beta\in B_\rho^+}\langle\nu,\beta^\vee\rangle .
		\]
		The set of these $\nu$ is Zariski dense, so the assumed equality becomes an identity of
		polynomials. By unique factorization, $F_t$ is then a constant times a product of
		affine linear forms, and taking homogeneous parts of top degree contradicts the first
		assertion.
	\end{proof}

	\subsection{Vanishing criteria}
	
	\begin{theorem}\label{thm:vanishing}
		Let $\lambda=\sum a_i\vp_i$ be dominant and $\nu=\lambda+\rho$.
		\begin{enumerate}
			\item $E_6$: $\chi_\lambda(C_2)\neq0$ if and only if $\tfrac32|\nu|^2$ is odd;
			$\chi_\lambda(t_{D_5})=0$ if and only if all $a_i$ are odd.
			\item $E_7$: $\chi_\lambda(C_2)\neq0$ if and only if $2|\nu|^2\equiv7\pmod8$;
			$\chi_\lambda(t_{E_6})\neq0$ if and only if $\lambda\in Q$, that is, $a_2+a_5+a_7$ is
			even; $\chi_\lambda(t^\pm_{D_6A_1})=0$ if and only if all $a_i$ are odd or
			$2|\nu|^2\equiv3\pmod8$.
			\item $E_8$: $\chi_\lambda(C_2)\neq0$ if and only if not all $a_i$ are odd and
			$\tfrac12|\nu|^2$ is even; $\chi_\lambda(t_{E_7A_1})=0$ if and only if all $a_i$ are
			odd.
		\end{enumerate}
	\end{theorem}
	
	\begin{proof}
		By Theorems~\ref{thm:reduction}, \ref{thm:principal}, \ref{thm:matched}
		and~\ref{thm:2adic} and Lemma~\ref{lem:E7central}, for each class $t$ the set of
		$\lambda$ with $\chi_\lambda(t)\neq0$ is the union of the orbits in the last two
		columns of Table~\ref{tab:regimes}, except $\cO_{D_6A_1}$ for $t_{E_6}$. Translate
		with the invariants of Table~\ref{tab:orbits} and Remark~\ref{rem:quadratic}.
	\end{proof}
	
	\section{Outer involutions of \texorpdfstring{$E_6$}{E6}}\label{sec:outer}
	
	Let $G=E_6$ and let $\sigma$ be the pinned diagram automorphism, which interchanges
	$\alpha_1\leftrightarrow\alpha_6$ and $\alpha_3\leftrightarrow\alpha_5$ and fixes
	$\alpha_2,\alpha_4$. We consider the group $G\rtimes\langle\sigma\rangle$. If
	$\lambda=\sigma\lambda$, that is, $\lambda=(a_1,a_2,a_3,a_4,a_3,a_1)$, the representation
	$V_\lambda$ extends to $G\rtimes\langle\sigma\rangle$, and we normalize the action of
	$\sigma$ so that it fixes a highest weight vector. If $\lambda\neq\sigma\lambda$, then
	$\sigma$ permutes the summands of $V_\lambda\oplus V_{\sigma\lambda}$ and its trace on the
	induced representation is $0$.
	
	Up to conjugacy, the outer involutions are represented by $\sigma$ and by $\sigma s_0$
	with $s_0=\alpha_2^\vee(-1)$; their centralizers in $G$ have types $F_4$ and $C_4$, and
	they correspond to the real forms $E_{6(-26)}$ and $E_{6(6)}$~\cite[Ch.~8]{Kac}. The trace
	of $\sigma$ and of $\sigma s_0$ on the adjoint representation is $52-26=26$ and $36-42=-6$
	respectively.

	Let $\pi:T\to T_\sigma=T/(\sigma-1)T$ be the quotient map; the character lattice of
	$T_\sigma$ is $X^*(T)^\sigma$. The restriction of $\pi$ to $(T^\sigma)^\circ$ is an isogeny
	of degree four. Indeed, on cocharacters it is the map $X_*(T)^\sigma\to X_*(T)_\sigma$; the
	simple coroots form a basis of $X_*(T)$, and this map sends $\alpha_1^\vee+\alpha_6^\vee$
	and $\alpha_3^\vee+\alpha_5^\vee$ to twice the classes of $\alpha_1^\vee$ and
	$\alpha_3^\vee$, and $\alpha_2^\vee$, $\alpha_4^\vee$ to their classes.
	\begin{proposition}[Jantzen's twining formula~\cite{Jan}; see~\cite{KLP}]\label{prop:twining}
		Let $\Phi_o$ be the root system on $\mathfrak h^\sigma$ with simple roots
		\[
		\beta_1=\alpha_1+\alpha_6,\quad\beta_2=\alpha_3+\alpha_5,\quad\beta_3=\alpha_4,\quad
		\beta_4=\alpha_2
		\]
		(restricted to $\mathfrak h^\sigma$). It is of type $F_4$, with $\beta_1,\beta_2$ long.
		For $\sigma$-stable $\lambda=(a_1,a_2,a_3,a_4,a_3,a_1)$ and $s\in(T^\sigma)^\circ$,
		\[
		\tr(\sigma s\mid V_\lambda)=\chi^{F_4}_{(a_1,a_3,a_4,a_2)}(\pi(s)),
		\]
		where $\chi^{F_4}_{(b_1,b_2,b_3,b_4)}$ is the irreducible character of $F_4(\C)$ with
		highest weight $\sum b_i\vp_i$ in Bourbaki's labelling. We identify its
		maximal torus with $T_\sigma$ using the orbit root system $\Phi_o$.
	\end{proposition}

	\begin{theorem}\label{thm:outer}
		Let $\lambda=(a_1,a_2,a_3,a_4,a_3,a_1)$ be $\sigma$-stable, and put
		$(b_1,b_2,b_3,b_4)=(a_1,a_3,a_4,a_2)$.
		\begin{enumerate}
			\item $\tr(\sigma\mid V_\lambda)=\dim V^{F_4}_{(b_1,b_2,b_3,b_4)}$; in particular it is
			positive.
			\item We have $\tr(\sigma s_0\mid V_\lambda)=\chi^{F_4}_{(b_1,b_2,b_3,b_4)}(t_9)$,
			where $t_9$ is the involution of $F_4(\C)$ with centralizer $\Spin(9,\C)$. Hence
			$\tr(\sigma s_0\mid V_\lambda)=0$ if and only if $a_2$ and $a_4$ are both odd;
			otherwise
			\[
			\tr(\sigma s_0\mid V_\lambda)=(-1)^{a_2+a_4}2^{-7}
			 \dim V^{\Spin(9)}_{u^*-\rho_{B_4}},
			\]
			where $\rho_{B_4}=(7,5,3,1)/2$ and $u^*$ is given in part~(3).
			\item \textup{(The $C_4$ form.)} Put $A=a_1+1$, $B=a_3+1$, $C=a_4+1$, $D=a_2+1$, and
			unless $a_2$ and $a_4$ are both odd, let $u^*\in\Z^4$ be given by
			Table~\ref{tab:ustar}. Then $u^*_1>u^*_2>u^*_3>u^*_4>0$, and
			\[
			\tr(\sigma s_0\mid V_\lambda)=(-1)^{a_2+a_4}\,\frac18\,
			\dim V^{\Sp(8,\C)}\bigl(u^*-\rho_{C_4}\bigr),\qquad \rho_{C_4}=(4,3,2,1),
			\]
			where $\dim V^{\Sp(8,\C)}(u-\rho_{C_4})=\prod_iu_i\prod_{i<j}(u_i^2-u_j^2)/3628800$ is
			the dimension of the irreducible representation of $\Sp(8,\C)$ with highest weight
			$u-\rho_{C_4}$ in $\varepsilon$-coordinates.
		\end{enumerate}
	\end{theorem}
	
	\begin{table}[ht]
		\centering
		\renewcommand{\arraystretch}{1.25}
		\begin{tabular}{@{}ll@{}}
			\toprule
			parities & $u^*$\\
			\midrule
			$a_4$ odd, $a_2$ even & $\bigl(A+2B+\tfrac32C+D,\ A+B+\tfrac12C,\ B+\tfrac12C,\
			\tfrac12C\bigr)$\\
			$a_4$ even, $a_2$ odd & $\bigl(A+2B+C+\tfrac12D,\ A+B+C+\tfrac12D,\
			B+C+\tfrac12D,\ \tfrac12D\bigr)$\\
			$a_4$, $a_2$ even & $\bigl(A+2B+\tfrac12(3C+D),\ A+B+\tfrac12(C+D),\
			B+\tfrac12(C+D),\ \tfrac12(C+D)\bigr)$\\
			\bottomrule
		\end{tabular}
		\medskip
		\caption{The weight $u^*$ in Theorem~\ref{thm:outer}(3). In each case the entries are
			integers.}
		\label{tab:ustar}
	\end{table}
	
	\begin{proof}
		Part~(1) is Proposition~\ref{prop:twining} with $s=1$. For part~(2), note that
		$s_0=\alpha_2^\vee(-1)$ lies in $(T^\sigma)^\circ$ because $\alpha_2$ is fixed by
		$\sigma$. Its image $\pi(s_0)=\beta_4^\vee(-1)$ fixes a root subsystem of type $B_4$ of
		$\Phi_o$, so $\pi(s_0)$ is a representative of $t_9$, and
		Proposition~\ref{prop:twining} gives the first assertion. The vanishing criterion is
		that of~Theorem~2.1 of \fourref; we verify it together with the two dimension
		formulas.

		Fix the parities of $a_1,a_2,a_3,a_4$ and write $a_i=a_i^0+2k_i$ with
		$a_i^0\in\{0,1\}$. Since $t_9^2=1$, the phases in the singular Weyl formula for $F_4$
		at $t_9$ are constant on this class, and, as in the proof of
		Theorem~\ref{thm:reduction}, the numerator is a polynomial in $k$ of degree at most
		$|\Phi^+(B_4)|=16$. In the four classes with $a_2$ and $a_4$ both odd we compare it with
		zero. In each of the other twelve classes the entries of $u^*$ in
		Table~\ref{tab:ustar} are integers, because $C$ is even when $a_4$ is odd, $D$ is even
		when $a_2$ is odd, and $C+D$ is even when $a_2$ and $a_4$ are both even. The successive
		differences of the entries of $u^*$ are positive, so $u^*_1>u^*_2>u^*_3>u^*_4>0$ and
		$u^*-\rho_{C_4}$ is dominant and integral. Since the entries of $u^*$ are affine linear
		in $k$, the right-hand side of part~(3) is a polynomial in $k$ of degree at most $16$.

		By exact computation the two sides agree at all $4845$ points of $\Delta_{16}$ in each
		of the $16$ classes (Section~\ref{sec:computations}), so they agree everywhere by
		Lemma~\ref{lem:newton}. Since a dimension is positive, there are no zeros outside the
		four vanishing classes. Finally, $u^*-\rho_{B_4}$ is a dominant spin weight of $B_4$. The
		Weyl dimension formulas for $B_4$ and $C_4$ at $u^*$ have the same numerator
		$\prod_i u_i^*\prod_{i<j}((u_i^*)^2-(u_j^*)^2)$ and the denominators $226800$ and
		$3628800$, whose ratio is $16$; this gives part~(2).
	\end{proof}
	
	\begin{remark}
		The fixed group of $\sigma s_0$ in $G$ is $\mathrm{PSp}(8,\C)$, the complexification
		of the compact fixed group for the symmetric pair EI (see~\cite[p.~533]{Wat}). Its
		Langlands dual is $\Spin(9,\C)$, while $\Sp(8,\C)$ has dual $\mathrm{SO}(9,\C)$. The
		representation of $\Sp(8,\C)$ in part~(3) need not factor through the fixed group: for
		$\lambda=0$ we get $u^*=(5,3,2,1)$, that is, the natural eight-dimensional
		representation, on which $-I$ acts by $-1$. For $\lambda=\vp_2$ we have $A=B=C=1$,
		$D=2$ and $u^*=(5,4,3,1)$, and $\tr(\sigma s_0\mid V_{\vp_2})=-\tfrac18\cdot48=-6$.
	\end{remark}
	
	\begin{remark}[Consistency checks]\label{rem:jantzencheck}
		The traces of $\sigma$ and $\sigma s_0$ on the adjoint representation, $26$ and $-6$,
		can be read off from the fixed subalgebras $\mathfrak f_4$ and $\mathfrak{sp}_8$, without
		Proposition~\ref{prop:twining}. For an involution $g$ we have
		$\tr(g\mid S^2\mathfrak g)=\frac12(\tr(g\mid\mathfrak g)^2+78)$ and
		$\tr(g\mid\Lambda^2\mathfrak g)=\frac12(\tr(g\mid\mathfrak g)^2-78)$, and
		$S^2(78)=1\oplus650\oplus2430$, $\Lambda^2(78)=78\oplus2925$. The values of
		Table~\ref{tab:outer} give $1+52+324=377$ and $26+273=299$ at $\sigma$, and
		$1+20+36=57$ and $-6-15=-21$ at $\sigma s_0$, in agreement with these identities. This
		confirms the labelling $(a_1,a_3,a_4,a_2)$ in Proposition~\ref{prop:twining} and the choice
		of normalization of $\sigma$ on $650$, $2430$ and $2925$.
	\end{remark}
	
	\section{Worked examples}\label{sec:worked}
	
	For $\lambda=\vp_1$ the same Weyl element works in all three types.
	Take $w=s_2s_3$, where $s_i$ denotes the reflection in $\alpha_i$.
	The two reflections commute and $\varepsilon(w)=1$. In type $E_7$
	the centre contributes a further sign.
	
	\subsection{\texorpdfstring{$E_8$}{E8} and \texorpdfstring{$\lambda=\vp_1$}{lambda=omega1}}
	Here $\dim V_{\vp_1}=3875$ and $\nu=\rho+\vp_1=(2,1,1,1,1,1,1,1)$. The residue of $\nu$ lies in the
	principal orbit $W\rho$, so $\chi_{\vp_1}(C_2)$ is a single term and $\chi_{\vp_1}(t_{E_7A_1})$ is
	alternating (Table~\ref{tab:regimes}). Following Definition~\ref{def:dlambda} we find $w\in W$ with
	$\varepsilon(w)=1$ and
	\[
	w\nu=(3,-1,-1,3,1,1,1,1)\in\rho+2P,
	\]
	dominant for $B_\rho^+$. In the coordinates of Table~\ref{tab:gamma},
	$\bigl(\langle w\nu,\gamma_j^\vee\rangle\bigr)_{j=1}^8=(2,2,4,2,2,2,2,2)$, so $\frac12w\nu-\rho_{D_8}$ has labels
	$(0,0,1,0,0,0,0,0)$, the third fundamental representation $\Lambda^3\C^{16}$ of $\Spin_{16}$, of
	dimension $d_\lambda=560$. Theorem~\ref{thm:principal} gives
	\[
	\chi_{\vp_1}(C_2)=\varepsilon(w)\frac{d_\lambda}{d_0}=\frac{560}{16}=35 .
	\]
	For $t_{E_7A_1}$ we use Theorem~\ref{thm:reduced}. The $D_8$ coordinates of $w\nu$ are
	$x=(16,14,12,8,6,4,2,0)$, so that
	\[
	p_2=716,\quad p_4=130352,\quad p_6=27605696,\quad p_8=6219260672,\quad e_8=0,
	\]
	and the polynomial $g_{t_{E_7A_1}}$ takes the value $\frac3{35}$. Hence
	$\chi_{\vp_1}(t_{E_7A_1})=35\cdot\frac3{35}=3$. Both values agree with Table~\ref{tab:fund}, and
	$v_2(3)=v_2(35)=0$ as Theorem~\ref{thm:2adic} requires.
	
	\subsection{\texorpdfstring{$E_7$}{E7} and \texorpdfstring{$\lambda=\vp_1$}{lambda=omega1}: the role of the centre}
	Here $\dim V_{\vp_1}=133$, $\nu=(2,1,1,1,1,1,1)$, and again $\bar\nu\in W\rho$. We find $\varepsilon(w)=1$
	and $w\nu=(3,-1,-1,3,1,1,1)$. Then $\mu=\frac12(w\nu-\rho)=(1,-1,-1,1,0,0,0)$, and
	$\mu\notin Q$ since the sum of its second, fifth and seventh coordinates is odd; so
	$\sigma(w\nu)=\mu(z)=-1$ in Theorem~\ref{thm:principal}. The labels
	$\langle w\nu,\gamma_j^\vee\rangle$ are $(2,2,2,2,4,2,2)$, so $\frac12w\nu-\rho_{A_7}$ has labels
	$(0,0,0,0,1,0,0)$, the representation $\Lambda^5\C^8$ of $\SL_8$, and $d_\lambda=56$. Hence
	\[
	\chi_{\vp_1}(C_2)=\varepsilon(w)\,\sigma(w\nu)\,\frac{56}8=-7 .
	\]
	For $t^+_{D_6A_1}$ the $A_7$ coordinates are $x=\frac14(31,23,15,7,-1,-17,-25,-33)$, with
	$p_3=-\frac{675}4$, so $g=-\frac4{945}p_3=\frac57$; since $\sigma_t=1$ for this class,
	Theorem~\ref{thm:reduced} gives $\chi_{\vp_1}(t^+_{D_6A_1})=1\cdot\frac{56}8\cdot\frac57=5$. Note that
	the sign $\mu(z)$ appears in the value at $C_2$ but not in the value at $t^+_{D_6A_1}$.
	
	\subsection{\texorpdfstring{$E_6$}{E6} and \texorpdfstring{$\lambda=\vp_1$}{lambda=omega1}}
	Here $\dim V_{\vp_1}=27$, $\nu=(2,1,1,1,1,1)$ and $\frac32|\nu|^2$ is odd, so $\bar\nu\in W\rho$
	(Table~\ref{tab:orbits}). We find $\varepsilon(w)=1$ and $w\nu=(3,-1,-1,3,1,1)$, with labels
	$(4,2,2,2,2)$ on $\gamma_1,\dots,\gamma_5$ and $a=\langle w\nu,\gamma_0^\vee\rangle=2$. So
	$\frac12w\nu-\rho_{A_5+A_1}$ has labels $(1,0,0,0,0\,|\,0)$, the representation $\C^6\otimes\C$ of
	$\SL_6\times\SL_2$, and $d_\lambda=6$, $\chi_{\vp_1}(C_2)=6/2=3$. The $A_5$ coordinates are
	$x=\frac13(20,8,2,-4,-10,-16)$, with $p_2=\frac{280}3$ and $p_4=\frac{26656}9$, and
	\[
	g_{t_{D_5}}=\tfrac1{5040}\bigl(4p_2^2-16p_4+12p_2a^2-21a^4\bigr)=-\tfrac53,
	\qquad\chi_{\vp_1}(t_{D_5})=3\cdot\bigl(-\tfrac53\bigr)=-5 .
	\]
	Example~\ref{ex:twelve} gets the same number from the twelve-term alternating sum.
	
	\subsection{The matched orbit and the vanishing criteria}
	For $\lambda=\vp_7$ in $E_7$, the shifted weight $(1,1,1,1,1,1,2)$
	is the base point of $\cO_{D_6A_1}$. Here $|\nu|^2=228$ and
	$\lambda\notin Q$. Theorem~\ref{thm:vanishing} gives
	$\chi_{\vp_7}(C_2)=\chi_{\vp_7}(t_{E_6})=0$.
	The $\SL_2$ factor contributes $d_\lambda=2$, so
	Theorem~\ref{thm:matched} gives $\chi_{\vp_7}(t^\pm_{D_6A_1})=\pm8$.

	In $E_8$ take $\lambda=\vp_7+\vp_8$. Then $\nu$ is the base point
	of $\cO_{E_7A_1}$ and $\frac12|\nu|^2=403$. Thus
	$\chi_\lambda(C_2)=0$ and $\chi_\lambda(t_{E_7A_1})=2^{11}\cdot2=4096$.
	
	\section{Tables of values}\label{sec:examples}
	
	Table~\ref{tab:fund} lists the values at the fundamental representations; the column
	$t^-_{D_6A_1}$ follows from~\eqref{eq:tminus}. For the adjoint representations
	($\vp_2$ for $E_6$, $\vp_1$ for $E_7$, $\vp_8$ for $E_8$) the values are
	$\dim\mathfrak k-\dim\mathfrak p$. For $E_8$, $\vp_8$ restricts to $D_8$ as
	$120\oplus128$ and to $E_7\times\SL_2$ as $(133,1)\oplus(1,3)\oplus(56,2)$, giving
	$120-128=-8$ and $136-112=24$.
	
	\begin{table}[ht]
		\centering
		\renewcommand{\arraystretch}{1.12}
		\begin{tabular}{@{}crrr@{\qquad}crrrrr@{}}
			\toprule
			\multicolumn{4}{c}{$E_6$} & \multicolumn{6}{c}{$E_7$}\\
			$i$ & $\dim V_{\vp_i}$ & $t_{D_5}$ & $C_2$ & $i$ & $\dim V_{\vp_i}$ &
			$t^+_{D_6A_1}$ & $t^-_{D_6A_1}$ & $C_2$ & $t_{E_6}$\\
			\midrule
			1 & 27 & $-5$ & $3$ & 1 & 133 & $5$ & $5$ & $-7$ & $25$\\
			2 & 78 & $14$ & $-2$ & 2 & 912 & $-16$ & $16$ & $0$ & $0$\\
			3 & 351 & $-1$ & $-9$ & 3 & 8645 & $-59$ & $-59$ & $-35$ & $221$\\
			4 & 2925 & $45$ & $-35$ & 4 & 365750 & $-330$ & $-330$ & $350$ & $350$\\
			5 & 351 & $-1$ & $-9$ & 5 & 27664 & $-144$ & $144$ & $0$ & $0$\\
			6 & 27 & $-5$ & $3$ & 6 & 1539 & $3$ & $3$ & $27$ & $27$\\
			&&&& 7 & 56 & $8$ & $-8$ & $0$ & $0$\\
			\bottomrule
		\end{tabular}
		
		\medskip
		\begin{tabular}{@{}crrr@{}}
			\toprule
			\multicolumn{4}{c}{$E_8$}\\
			$i$ & $\dim V_{\vp_i}$ & $C_2$ & $t_{E_7A_1}$\\
			\midrule
			1 & 3875 & $35$ & $3$\\
			2 & 147250 & $50$ & $-494$\\
			3 & 6696000 & $-960$ & $-2496$\\
			4 & 6899079264 & $-41888$ & $-12320$\\
			5 & 146325270 & $3094$ & $-17290$\\
			6 & 2450240 & $832$ & $-1216$\\
			7 & 30380 & $-84$ & $140$\\
			8 & 248 & $-8$ & $24$\\
			\bottomrule
		\end{tabular}
		\medskip
		\caption{Values at the fundamental representations.}
		\label{tab:fund}
	\end{table}
	
	\begin{example}
		For every fundamental weight $\vp_i$ of $E_8$, the shifted weight
		$\vp_i+\rho$ lies in the principal orbit, since $\chi_{\vp_i}(C_2)\ne0$.
		As Theorem~\ref{thm:2adic} predicts, the two $E_8$ columns of Table~\ref{tab:fund}
		have the same $2$-adic valuations; for example $-2496=-2^6\cdot39$ and $-960=-2^6\cdot15$
		for $i=3$, and $-12320=-2^5\cdot385$ and $-41888=-2^5\cdot1309$ for $i=4$. For $E_7$ and
		$\lambda=\vp_2$ we have $\lambda\notin Q$, so $\chi_{\vp_2}(C_2)=\chi_{\vp_2}(t_{E_6})=0$,
		while $\bar\nu\in\cO_{D_6A_1}$ and $\chi_{\vp_2}(t^\pm_{D_6A_1})=\mp16=\mp2^2\cdot4$, as in
		Theorem~\ref{thm:matched}.
	\end{example}
	
	For example, the restriction of the $26$-dimensional $F_4$-module
	to $\Spin(9)$ is $1\oplus9\oplus16$. Its central involution therefore
	has trace $1+9-16=-6$. On the $52$-dimensional module the decomposition
	$36\oplus16$ gives $20$. These are the entries for $\vp_2$ and
	$\vp_1+\vp_6$ in Table~\ref{tab:outer}. The last row vanishes by
	Theorem~\ref{thm:outer} since $a_2=a_4=1$.
	
	\begin{table}[ht]
		\centering
		\renewcommand{\arraystretch}{1.12}
		\begin{tabular}{@{}lrlrrlr@{}}
			\toprule
			$\lambda$ & $\dim V_\lambda$ & $F_4$ weight & $\tr(\sigma)$ & $\tr(\sigma s_0)$ &
			$u^*-\rho_{C_4}$ & $\dim V^{\Sp(8)}$\\
			\midrule
			$0$ & 1 & $(0,0,0,0)$ & 1 & 1 & $(1,0,0,0)$ & 8\\
			$\vp_2$ & 78 & $(0,0,0,1)$ & 26 & $-6$ & $(1,1,1,0)$ & 48\\
			$\vp_1+\vp_6$ & 650 & $(1,0,0,0)$ & 52 & 20 & $(2,1,0,0)$ & 160\\
			$2\vp_2$ & 2430 & $(0,0,0,2)$ & 324 & 36 & $(2,1,1,1)$ & 288\\
			$\vp_4$ & 2925 & $(0,0,1,0)$ & 273 & $-15$ & $(3,0,0,0)$ & 120\\
			$\vp_1+\vp_2+\vp_6$ & 34749 & $(1,0,0,1)$ & 1053 & $-99$ & $(2,2,1,0)$ & 792\\
			$\vp_3+\vp_5$ & 70070 & $(0,1,0,0)$ & 1274 & 154 & $(3,1,1,0)$ & 1232\\
			$2\vp_1+2\vp_6$ & 85293 & $(2,0,0,0)$ & 1053 & 189 & $(3,2,0,0)$ & 1512\\
			$\vp_2+\vp_4$ & 105600 & $(0,0,1,1)$ & 4096 & 0 & --- & ---\\
			\bottomrule
		\end{tabular}
		\medskip
		\caption{Traces at the outer involutions of $E_6$ (Theorem~\ref{thm:outer}). The last
			two columns give the $\Sp(8,\C)$ highest weight in $\varepsilon$-coordinates and its
			dimension, so that $\tr(\sigma s_0)=(-1)^{a_2+a_4}\dim V^{\Sp(8)}/8$.}
		\label{tab:outer}
	\end{table}
	
	\section{Computations}\label{sec:computations}
	
	Starting from the Cartan matrix, we generate the roots and coroots
	by simple reflections. Two elements $r,r'\in W$ represent the same
	coset in $W_t\backslash W$ precisely when $r^{-1}t=(r')^{-1}t$.
	We can distinguish these torus elements by the values of the
	fundamental weights. Since $t^4=1$, each $\vp_i(r^{-1}t)$ is a
	fourth root of unity. In Proposition~\ref{prop:coset} we therefore
	sum the real and imaginary parts separately in $\Z$ and check that
	the final division is exact. We checked the resulting values in
	three ways.
	\begin{itemize}
		\item $\chi_0(t)=1$ for every class, and the adjoint values equal
		$\dim\mathfrak k-\dim\mathfrak p$ (Table~\ref{tab:classes}).
		\item For the minuscule representations $V_{\vp_1}$ of $E_6$ and $V_{\vp_7}$ of
		$E_7$, and the adjoint representation of $E_8$, the values agree with direct sums over
		the weights.
		\item On the principal class we compare the coset sum with the
		product in Theorem~\ref{thm:principal}(3) for every highest weight
		whose fundamental weight coefficients are zero or one.
	\end{itemize}
	The proofs use the following finite computations.
	\begin{enumerate}
		\item The constants $\chi_{\lambda_{\cO_t}}(t)$ of Table~\ref{tab:kappa} (one value
		for each non-principal class).
		\item For Theorem~\ref{thm:2adic}: the values at $\lambda=2\mu$ for all
		$\mu\in\Delta_{d_t}$, that is, $210$ weights for $t_{D_5}$, $120$ for
		$t^+_{D_6A_1}$, $6435$ for $t_{E_6}$ and $12870$ for $t_{E_7A_1}$, together with the
		values at $C_2$. In every case both values are nonzero with equal $2$-adic valuation.
		(The case $t^-_{D_6A_1}$ follows from~\eqref{eq:tminus}.)
		\item For Proposition~\ref{prop:nonlinear} we computed the ranks of the
		derivative matrices over $\mathbb F_{1009}$ by Gaussian elimination.
		For $E_6$ use $x_1,\dots,x_5,a$ and set $x_6=-\sum_{i=1}^5 x_i$.
		For $E_7$ use $x_1,\dots,x_7$ and set $x_8=-\sum_{i=1}^7 x_i$.
		For $E_8$ use all eight coordinates. In rank $n$ let $u_1$ consist of
		the first $n$ entries of $(-2,1,3,3,3,-3,-1,-3)$. The other vectors are
		\[
		\begin{array}{c|cc}
		 &u_2&u_3\\ \hline
		 E_6&(-1,-3,0,3,0,0)&(2,0,3,-2,-3,0)\\
		 E_7&(-3,0,3,0,0,2,0)&(3,-2,-3,0,-3,3,0)\\
		 E_8&(0,3,0,0,2,0,3,-2)&(-3,0,-3,3,0,0,1,3)
		\end{array}
		\]
		We substituted $Xu_1+Yu_2+Zu_3$ into each numerator before differentiating.
		\item For Theorem~\ref{thm:halving}: the two partial sums $S_1,S_2$ at $\nu=\rho+2\mu$ for all
		$\mu\in\Delta_{d_t}$ (the same $210$, $120$, $6435$ and $12870$ points), which agree in
		every case.
		\item For Theorem~\ref{thm:reduced} we evaluated the right side of
		\eqref{eq:normalized} on the same four simplices as in item~(2). It equals
		$g_t(\rho+2\mu)$ at all $19635$ points. In type $E_7$ for $t^\pm_{D_6A_1}$
		the multiplier is $(-1)^{m_2+m_5+m_7}$ for $\mu=\sum_i m_i\vp_i$.
		\item The orbits and invariants of Table~\ref{tab:orbits}, by enumeration of $P/2P$.
		\item For Theorem~\ref{thm:outer}(3): the character of $F_4(\C)$ at its $\Spin(9,\C)$
		involution, computed with the three-term coset formula of~Proposition~6.1 of \fourref,
		compared with the $C_4$ formula at $12\cdot4845=58140$ points and with
		zero at the other $4\cdot4845=19380$ points. As a further check the two
		sides agree for all $50625$ weights with $0\le a_i\le14$
		($11025$ of them in the vanishing classes).
	\end{enumerate}
	The program \texttt{ancillary.py} compares the formulas with the
	coset sums at $1000$ further dominant weights in each type, with
	labels between $0$ and $16$. It also tests Corollary~\ref{cor:single}
	at $100$ shifts for each of the seven equal-degree cases, counting
	the two central translates together. The shift coordinates range
	from $-4$ to $4$, so the translated weights need not be dominant.
	The program records the seed for these tests. Only the complete
	simplices enter the interpolation arguments.
	
	Claude assisted with preliminary numerical experiments and formula
	checks. ChatGPT (OpenAI) assisted in writing and running the verification
	programs, including the interpolation tests, the ranks of the derivative
	matrices and the reconstruction of the character tables. The scripts
	and their outputs are included in Online Resource~1.
	
	\section{Concluding remarks}\label{sec:remarks}
	
	\begin{remark}[Dual centralizers and vanishing]
		The comparison of centralizer dimensions in~Section~8 of \nppref{}
		takes a particularly simple form here. If
		$\dim Z_{\Ga}(\hat s_\nu)>\dim Z_G(t)$, the character vanishes by
		Theorem~\ref{thm:reduction}. Equality gives a single dimension
		formula. For the reverse strict inequality, the character is nonzero
		precisely on the principal orbit. In that case the irreducible factor
		of Proposition~\ref{prop:nonlinear} precludes a single Weyl dimension
		formula.
	\end{remark}
	
	\begin{remark}[Comparison with $F_4$]
		For $F_4(\C)$, which is not simply laced, the characters at the two involutions vanish for the same highest
		weights, and at the $\Spin(9,\C)$ involution every nonzero value is a single
		term (\fourref). In each of $E_6$, $E_7$ and $E_8$ the vanishing set depends on the
		class. By Theorem~\ref{thm:outer}, the $F_4$ result also describes the traces of the
		outer involution $\sigma s_0$ of $E_6$.
	\end{remark}
	
	\begin{remark}[Further questions]
		For $t_{E_6}$ the longest Weyl element pairs the summands in
		Theorem~\ref{thm:halving}. For the other three classes the two sums
		have different numbers of terms. What accounts for their equality?

		It would also be useful to determine the exponent of $2$ in
		$\kappa_t$ directly from the root systems in Table~\ref{tab:kappa}
		and to explain the equality of valuations in Theorem~\ref{thm:2adic}
		without interpolation.

		The argument of Theorem~\ref{thm:reduction} extends to $t^m$ central
		and residues modulo $mP$. We treat order $3$ in \emph{Characters of the complex exceptional groups at elements of order $3$}
        (\href{https://doi.org/10.48550/arXiv.2612.01148}{arXiv:2612.01148}) and orders $4$ and $6$ in a separate manuscript. The corresponding question for order $5$ is open.
	\end{remark}

	\appendix
	\section{Character tables}\label{sec:tables}
	
	Table~\ref{tab:E6classes} gives one highest weight with labels in
	$\{0,1\}$ for each residue class in type $E_6$. The orbit in each row
	is that of the shifted weight $\nu$. Tables~\ref{tab:E7samples}
	and~\ref{tab:E8samples} give the six smallest dimensions in each
	nonzero orbit among weights with $0\le a_i\le2$, and the unique
	weight in this range with $\bar\nu=0$. The supplementary tables
	contain all $64$, $128$ and $256$ binary weights in the three types,
	in CSV and plain text. On the principal
	orbit the last columns give $\chi_\lambda(t)/\chi_\lambda(C_2)$, which is always a quotient
	of odd integers (Theorem~\ref{thm:2adic}). Table~\ref{tab:single} gives, for the same
	representations, the highest weights $\mu^*$ and dimensions $d_\lambda$ in the
	single-term cases. For $E_7$ on $\cO_{E_6}$ and on $W\rho$ the stabilizer of the residue
	class in $W$ is twice as large as $W(B_\cO)$, and $\mu^*$ is determined only up to the
	diagram automorphism of $E_6$, respectively $A_7$; in all other cases it is unique. The
	values at $t^-_{D_6A_1}$ follow from~\eqref{eq:tminus}, and those at the outer
	involutions of $E_6$ are in Table~\ref{tab:outer}.
	
	\begin{table}[!htp]
		\centering
		\scriptsize
		\renewcommand{\arraystretch}{1.02}
		\setlength{\tabcolsep}{3.5pt}
		\begin{tabular}{@{}llrrr@{\hspace{14pt}}llrrr@{}}
			\toprule
			$\lambda$ & orbit & $\dim V_\lambda$ & $t_{D_5}$ & $C_2$ &
			$\lambda$ & orbit & $\dim V_\lambda$ & $t_{D_5}$ & $C_2$\\
			\midrule
			$(1,1,1,1,1,1)$ & $\{0\}$ & $2^{36}$ & 0 & 0 & $(0,0,0,0,1,0)$ & $W\rho$ & 351 & $-$1 & $-$9\\
			$(0,1,0,0,0,1)$ & $\cO_{D_5}$ & 1\,728 & $-$64 & 0 & $(0,0,1,0,0,0)$ & $W\rho$ & 351 & $-$1 & $-$9\\
			$(1,1,0,0,0,0)$ & $\cO_{D_5}$ & 1\,728 & $-$64 & 0 & $(1,0,0,0,0,1)$ & $W\rho$ & 650 & 10 & 10\\
			$(0,0,0,0,1,1)$ & $\cO_{D_5}$ & 5\,824 & $-$64 & 0 & $(0,0,0,1,0,0)$ & $W\rho$ & 2\,925 & 45 & $-$35\\
			$(1,0,1,0,0,0)$ & $\cO_{D_5}$ & 5\,824 & $-$64 & 0 & $(0,0,1,0,0,1)$ & $W\rho$ & 7\,371 & 75 & $-$21\\
			$(0,1,0,1,0,0)$ & $\cO_{D_5}$ & 105\,600 & 640 & 0 & $(1,0,0,0,1,0)$ & $W\rho$ & 7\,371 & 75 & $-$21\\
			$(1,0,0,0,1,1)$ & $\cO_{D_5}$ & 112\,320 & $-$64 & 0 & $(0,1,0,0,1,0)$ & $W\rho$ & 17\,550 & $-$50 & 30\\
			$(1,0,1,0,0,1)$ & $\cO_{D_5}$ & 112\,320 & $-$64 & 0 & $(0,1,1,0,0,0)$ & $W\rho$ & 17\,550 & $-$50 & 30\\
			$(0,1,1,0,0,1)$ & $\cO_{D_5}$ & 314\,496 & 640 & 0 & $(1,1,0,0,0,1)$ & $W\rho$ & 34\,749 & 189 & $-$3\\
			$(1,1,0,0,1,0)$ & $\cO_{D_5}$ & 314\,496 & 640 & 0 & $(0,0,0,1,0,1)$ & $W\rho$ & 51\,975 & $-$185 & $-$105\\
			$(0,0,1,0,1,1)$ & $\cO_{D_5}$ & 967\,680 & 1\,024 & 0 & $(1,0,0,1,0,0)$ & $W\rho$ & 51\,975 & $-$185 & $-$105\\
			$(1,0,1,0,1,0)$ & $\cO_{D_5}$ & 967\,680 & 1\,024 & 0 & $(0,0,1,0,1,0)$ & $W\rho$ & 70\,070 & $-$266 & 70\\
			$(1,1,0,0,1,1)$ & $\cO_{D_5}$ & 4\,200\,768 & 64 & 0 & $(0,1,0,0,1,1)$ & $W\rho$ & 252\,252 & $-$420 & 28\\
			$(1,1,1,0,0,1)$ & $\cO_{D_5}$ & 4\,200\,768 & 64 & 0 & $(1,1,1,0,0,0)$ & $W\rho$ & 252\,252 & $-$420 & 28\\
			$(0,0,0,1,1,1)$ & $\cO_{D_5}$ & 4\,752\,384 & 1\,024 & 0 & $(0,0,0,1,1,0)$ & $W\rho$ & 386\,100 & $-$460 & 180\\
			$(1,0,1,1,0,0)$ & $\cO_{D_5}$ & 4\,752\,384 & 1\,024 & 0 & $(0,0,1,1,0,0)$ & $W\rho$ & 386\,100 & $-$460 & 180\\
			$(0,1,0,1,1,0)$ & $\cO_{D_5}$ & 10\,378\,368 & $-$3\,456 & 0 & $(1,0,0,1,0,1)$ & $W\rho$ & 852\,930 & 1\,026 & $-$270\\
			$(0,1,1,1,0,0)$ & $\cO_{D_5}$ & 10\,378\,368 & $-$3\,456 & 0 & $(0,1,0,1,0,1)$ & $W\rho$ & 1\,640\,925 & $-$2\,275 & 45\\
			$(1,1,0,1,0,1)$ & $\cO_{D_5}$ & 23\,795\,200 & 7\,680 & 0 & $(1,1,0,1,0,0)$ & $W\rho$ & 1\,640\,925 & $-$2\,275 & 45\\
			$(1,0,0,1,1,1)$ & $\cO_{D_5}$ & 66\,830\,400 & 2\,880 & 0 & $(0,1,1,0,1,0)$ & $W\rho$ & 2\,453\,814 & $-$1\,674 & $-$378\\
			$(1,0,1,1,0,1)$ & $\cO_{D_5}$ & 66\,830\,400 & 2\,880 & 0 & $(0,0,1,1,0,1)$ & $W\rho$ & 5\,776\,056 & 440 & 504\\
			$(0,1,0,1,1,1)$ & $\cO_{D_5}$ & 115\,287\,744 & $-$64 & 0 & $(1,0,0,1,1,0)$ & $W\rho$ & 5\,776\,056 & 440 & 504\\
			$(1,1,1,1,0,0)$ & $\cO_{D_5}$ & 115\,287\,744 & $-$64 & 0 & $(1,0,1,0,1,1)$ & $W\rho$ & 12\,514\,788 & $-$924 & 4\\
			$(0,0,1,1,1,1)$ & $\cO_{D_5}$ & 376\,451\,712 & $-$8\,064 & 0 & $(0,1,1,0,1,1)$ & $W\rho$ & 30\,115\,800 & 6\,360 & $-$360\\
			$(1,0,1,1,1,0)$ & $\cO_{D_5}$ & 376\,451\,712 & $-$8\,064 & 0 & $(1,1,1,0,1,0)$ & $W\rho$ & 30\,115\,800 & 6\,360 & $-$360\\
			$(0,1,1,1,1,0)$ & $\cO_{D_5}$ & 734\,557\,824 & 13\,440 & 0 & $(0,0,1,1,1,0)$ & $W\rho$ & 34\,906\,950 & 4\,230 & $-$810\\
			$(0,1,1,1,1,1)$ & $\cO_{D_5}$ & 7\,263\,127\,872 & 64 & 0 & $(0,1,1,1,0,1)$ & $W\rho$ & 138\,881\,925 & 10\,885 & $-$315\\
			$(1,1,1,1,1,0)$ & $\cO_{D_5}$ & 7\,263\,127\,872 & 64 & 0 & $(1,1,0,1,1,0)$ & $W\rho$ & 138\,881\,925 & 10\,885 & $-$315\\
			$(0,0,0,0,0,0)$ & $W\rho$ & 1 & 1 & 1 & $(1,1,1,0,1,1)$ & $W\rho$ & 348\,985\,350 & $-$4\,410 & $-$490\\
			$(0,0,0,0,0,1)$ & $W\rho$ & 27 & $-$5 & 3 & $(1,1,0,1,1,1)$ & $W\rho$ & 1\,460\,917\,458 & 6\,930 & $-$126\\
			$(1,0,0,0,0,0)$ & $W\rho$ & 27 & $-$5 & 3 & $(1,1,1,1,0,1)$ & $W\rho$ & 1\,460\,917\,458 & 6\,930 & $-$126\\
			$(0,1,0,0,0,0)$ & $W\rho$ & 78 & 14 & $-$2 & $(1,0,1,1,1,1)$ & $W\rho$ & 3\,863\,940\,795 & 3\,003 & $-$5\\
			\bottomrule
		\end{tabular}
		\medskip
		\caption{$E_6$: the $64$ classes of $\lambda$ modulo $2$, represented by $\lambda$ with
			entries in $\{0,1\}$. Regimes: on $\{0\}$ both values vanish; on $\cO_{D_5}$ the value
			at $t_{D_5}$ is a single term ($\pm2^6d_\lambda$) and $C_2$ vanishes; on $W\rho$
			the value at $C_2$ is a single term and the value at $t_{D_5}$ is an alternating sum.}
		\label{tab:E6classes}
	\end{table}
	
	\begin{table}[p]
		\centering
		\scriptsize
		\renewcommand{\arraystretch}{1.05}
		\begin{tabular}{@{}llrrrr@{}}
			\toprule
			$\lambda$ & orbit & $\dim V_\lambda$ & $t_{D_5}$ & $C_2$ & $t_{D_5}/C_2$\\
			\midrule
			$(1,1,1,1,1,1)$ & $\{0\}$ & $2^{36}$ & 0 & 0 & \\
			\midrule
			$(0,1,0,0,0,1)$ & $\cO_{D_5}$ & 1\,728 & $-$64 & 0 & \\
			$(1,1,0,0,0,0)$ & $\cO_{D_5}$ & 1\,728 & $-$64 & 0 & \\
			$(0,0,0,0,1,1)$ & $\cO_{D_5}$ & 5\,824 & $-$64 & 0 & \\
			$(1,0,1,0,0,0)$ & $\cO_{D_5}$ & 5\,824 & $-$64 & 0 & \\
			$(0,1,0,1,0,0)$ & $\cO_{D_5}$ & 105\,600 & 640 & 0 & \\
			$(1,0,0,0,1,1)$ & $\cO_{D_5}$ & 112\,320 & $-$64 & 0 & \\
			\midrule
			$(0,0,0,0,0,0)$ & $W\rho$ & 1 & 1 & 1 & $1$\\
			$(0,0,0,0,0,1)$ & $W\rho$ & 27 & $-$5 & 3 & $-5/3$\\
			$(1,0,0,0,0,0)$ & $W\rho$ & 27 & $-$5 & 3 & $-5/3$\\
			$(0,1,0,0,0,0)$ & $W\rho$ & 78 & 14 & $-$2 & $-7$\\
			$(0,0,0,0,0,2)$ & $W\rho$ & 351 & 31 & 15 & $31/15$\\
			$(0,0,0,0,1,0)$ & $W\rho$ & 351 & $-$1 & $-$9 & $1/9$\\
			\bottomrule
		\end{tabular}
		\medskip
		\caption{$E_6$: the six smallest dimensions in each nonzero orbit for $0\le a_i\le2$, and the sole example in the zero orbit.}
		\label{tab:E6samples}
	\end{table}
	
	\begin{table}[p]
		\centering
		\scriptsize
		\renewcommand{\arraystretch}{1.05}
		\setlength{\tabcolsep}{4pt}
		\begin{tabular}{@{}llrrrrrr@{}}
			\toprule
			$\lambda$ & orbit & $\dim V_\lambda$ & $t^+_{D_6A_1}$ & $C_2$ & $t_{E_6}$ &
			$t^+_{D_6A_1}/C_2$ & $t_{E_6}/C_2$\\
			\midrule
			$(1,1,1,1,1,1,1)$ & $\{0\}$ & $2^{63}$ & 0 & 0 & 0 &  & \\
			\midrule
			$(1,0,1,0,0,0,0)$ & $\cO_{E_6}$ & 573\,440 & 0 & 0 & 4\,096 &  & \\
			$(1,1,0,0,0,0,1)$ & $\cO_{E_6}$ & 3\,424\,256 & 0 & 0 & $-$4\,096 &  & \\
			$(0,1,0,0,0,1,1)$ & $\cO_{E_6}$ & 23\,969\,792 & 0 & 0 & 4\,096 &  & \\
			$(0,0,0,0,1,1,1)$ & $\cO_{E_6}$ & 350\,830\,592 & 0 & 0 & $-$4\,096 &  & \\
			$(1,0,1,0,0,1,0)$ & $\cO_{E_6}$ & 378\,224\,640 & 0 & 0 & 110\,592 &  & \\
			$(1,0,1,0,0,0,2)$ & $\cO_{E_6}$ & 407\,486\,464 & 0 & 0 & $-$110\,592 &  & \\
			\midrule
			$(0,0,0,0,0,0,1)$ & $\cO_{D_6A_1}$ & 56 & 8 & 0 & 0 &  & \\
			$(0,1,0,0,0,0,0)$ & $\cO_{D_6A_1}$ & 912 & $-$16 & 0 & 0 &  & \\
			$(1,0,0,0,0,0,1)$ & $\cO_{D_6A_1}$ & 6\,480 & 48 & 0 & 0 &  & \\
			$(0,0,0,0,1,0,0)$ & $\cO_{D_6A_1}$ & 27\,664 & $-$144 & 0 & 0 &  & \\
			$(0,0,0,0,0,1,1)$ & $\cO_{D_6A_1}$ & 51\,072 & 128 & 0 & 0 &  & \\
			$(1,1,0,0,0,0,0)$ & $\cO_{D_6A_1}$ & 86\,184 & 24 & 0 & 0 &  & \\
			\midrule
			$(0,0,0,0,0,0,0)$ & $W\rho$ & 1 & 1 & 1 & 1 & $1$ & $1$\\
			$(1,0,0,0,0,0,0)$ & $W\rho$ & 133 & 5 & $-$7 & 25 & $-5/7$ & $-25/7$\\
			$(0,0,0,0,0,0,2)$ & $W\rho$ & 1\,463 & 55 & $-$21 & $-$53 & $-55/21$ & $53/21$\\
			$(0,0,0,0,0,1,0)$ & $W\rho$ & 1\,539 & 3 & 27 & 27 & $1/9$ & $1$\\
			$(2,0,0,0,0,0,0)$ & $W\rho$ & 7\,371 & 75 & 63 & 351 & $25/21$ & $39/7$\\
			$(0,0,1,0,0,0,0)$ & $W\rho$ & 8\,645 & $-$59 & $-$35 & 221 & $59/35$ & $-221/35$\\
			\bottomrule
		\end{tabular}
		\medskip
		\caption{$E_7$: the six smallest dimensions in each orbit for $0\le a_i\le2$ (one in
			$\{0\}$). On $\cO_{E_6}$ only $t_{E_6}$ is nonzero, on $\cO_{D_6A_1}$ only
			$t^\pm_{D_6A_1}$; on $W\rho$ all three are nonzero.}
		\label{tab:E7samples}
	\end{table}
	
	\begin{table}[p]
		\centering
		\scriptsize
		\renewcommand{\arraystretch}{1.05}
		\begin{tabular}{@{}llrrrr@{}}
			\toprule
			$\lambda$ & orbit & $\dim V_\lambda$ & $C_2$ & $t_{E_7A_1}$ & $t_{E_7A_1}/C_2$\\
			\midrule
			$(1,1,1,1,1,1,1,1)$ & $\{0\}$ & $2^{120}$ & 0 & 0 & \\
			\midrule
			$(0,0,0,0,0,0,1,1)$ & $\cO_{E_7A_1}$ & 4\,096\,000 & 0 & 4\,096 & \\
			$(0,1,0,0,0,0,0,1)$ & $\cO_{E_7A_1}$ & 26\,411\,008 & 0 & $-$8\,192 & \\
			$(1,1,0,0,0,0,0,0)$ & $\cO_{E_7A_1}$ & 301\,694\,976 & 0 & 12\,288 & \\
			$(1,0,0,0,0,0,1,1)$ & $\cO_{E_7A_1}$ & 8\,634\,368\,000 & 0 & 114\,688 & \\
			$(1,0,1,0,0,0,0,0)$ & $\cO_{E_7A_1}$ & 8\,634\,368\,000 & 0 & $-$16\,384 & \\
			$(0,0,0,0,1,0,0,1)$ & $\cO_{E_7A_1}$ & 20\,288\,765\,952 & 0 & $-$344\,064 & \\
			\midrule
			$(0,0,0,0,0,0,0,0)$ & $W\rho$ & 1 & 1 & 1 & $1$\\
			$(0,0,0,0,0,0,0,1)$ & $W\rho$ & 248 & $-$8 & 24 & $-3$\\
			$(1,0,0,0,0,0,0,0)$ & $W\rho$ & 3\,875 & 35 & 3 & $3/35$\\
			$(0,0,0,0,0,0,0,2)$ & $W\rho$ & 27\,000 & 120 & 408 & $17/5$\\
			$(0,0,0,0,0,0,1,0)$ & $W\rho$ & 30\,380 & $-$84 & 140 & $-5/3$\\
			$(0,1,0,0,0,0,0,0)$ & $W\rho$ & 147\,250 & 50 & $-$494 & $-247/25$\\
			\bottomrule
		\end{tabular}
		\medskip
		\caption{$E_8$: the six smallest dimensions in each orbit for $0\le a_i\le2$ (one in
			$\{0\}$).}
		\label{tab:E8samples}
	\end{table}
	
	\begin{table}[p]
		\centering
		\scriptsize
		\renewcommand{\arraystretch}{1.05}
		\setlength{\tabcolsep}{4pt}
		\begin{tabular}{@{}lllllllr@{}}
			\toprule
			$G$ & $\lambda$ & orbit & class & $\chi_\lambda(t)$ & $H_\cO$ & $\mu^*$ & $d_\lambda$\\
			\midrule
			$E_6$ & $(0,1,0,0,0,1)$ & $\cO_{D_5}$ & $t_{D_5}$ & $-$64 & $\Spin_{10}$ & $(0,0,0,0,0)$ & 1\\
			$E_6$ & $(1,1,0,0,0,0)$ & $\cO_{D_5}$ & $t_{D_5}$ & $-$64 & $\Spin_{10}$ & $(0,0,0,0,0)$ & 1\\
			$E_6$ & $(0,0,0,0,1,1)$ & $\cO_{D_5}$ & $t_{D_5}$ & $-$64 & $\Spin_{10}$ & $(0,0,0,0,0)$ & 1\\
			$E_6$ & $(1,0,1,0,0,0)$ & $\cO_{D_5}$ & $t_{D_5}$ & $-$64 & $\Spin_{10}$ & $(0,0,0,0,0)$ & 1\\
			$E_6$ & $(0,1,0,1,0,0)$ & $\cO_{D_5}$ & $t_{D_5}$ & 640 & $\Spin_{10}$ & $(1,0,0,0,0)$ & 10\\
			$E_6$ & $(1,0,0,0,1,1)$ & $\cO_{D_5}$ & $t_{D_5}$ & $-$64 & $\Spin_{10}$ & $(0,0,0,0,0)$ & 1\\
			\midrule
			$E_6$ & $(0,0,0,0,0,0)$ & $W\rho$ & $C_2$ & 1 & $\SL_6\times\SL_2$ & $(0,0,0,0,0 \,|\, 1)$ & 2\\
			$E_6$ & $(0,0,0,0,0,1)$ & $W\rho$ & $C_2$ & 3 & $\SL_6\times\SL_2$ & $(0,0,0,0,1 \,|\, 0)$ & 6\\
			$E_6$ & $(1,0,0,0,0,0)$ & $W\rho$ & $C_2$ & 3 & $\SL_6\times\SL_2$ & $(1,0,0,0,0 \,|\, 0)$ & 6\\
			$E_6$ & $(0,1,0,0,0,0)$ & $W\rho$ & $C_2$ & $-$2 & $\SL_6\times\SL_2$ & $(0,0,0,0,0 \,|\, 3)$ & 4\\
			$E_6$ & $(0,0,0,0,0,2)$ & $W\rho$ & $C_2$ & 15 & $\SL_6\times\SL_2$ & $(0,0,0,1,0 \,|\, 1)$ & 30\\
			$E_6$ & $(0,0,0,0,1,0)$ & $W\rho$ & $C_2$ & $-$9 & $\SL_6\times\SL_2$ & $(1,0,0,0,0 \,|\, 2)$ & 18\\
			\midrule
			$E_7$ & $(1,0,1,0,0,0,0)$ & $\cO_{E_6}$ & $t_{E_6}$ & 4\,096 & $E_6$ & $(0,0,0,0,0,0)$ & 1\\
			$E_7$ & $(1,1,0,0,0,0,1)$ & $\cO_{E_6}$ & $t_{E_6}$ & $-$4\,096 & $E_6$ & $(0,0,0,0,0,0)$ & 1\\
			$E_7$ & $(0,1,0,0,0,1,1)$ & $\cO_{E_6}$ & $t_{E_6}$ & 4\,096 & $E_6$ & $(0,0,0,0,0,0)$ & 1\\
			$E_7$ & $(0,0,0,0,1,1,1)$ & $\cO_{E_6}$ & $t_{E_6}$ & $-$4\,096 & $E_6$ & $(0,0,0,0,0,0)$ & 1\\
			$E_7$ & $(1,0,1,0,0,1,0)$ & $\cO_{E_6}$ & $t_{E_6}$ & 110\,592 & $E_6$ & $(0,0,0,0,0,1)$ & 27\\
			$E_7$ & $(1,0,1,0,0,0,2)$ & $\cO_{E_6}$ & $t_{E_6}$ & $-$110\,592 & $E_6$ & $(1,0,0,0,0,0)$ & 27\\
			\midrule
			$E_7$ & $(0,0,0,0,0,0,1)$ & $\cO_{D_6A_1}$ & $t^+_{D_6A_1}$ & 8 & $\Spin_{12}\times\SL_2$ & $(0,0,0,0,0,0 \,|\, 1)$ & 2\\
			$E_7$ & $(0,1,0,0,0,0,0)$ & $\cO_{D_6A_1}$ & $t^+_{D_6A_1}$ & $-$16 & $\Spin_{12}\times\SL_2$ & $(0,0,0,0,0,0 \,|\, 3)$ & 4\\
			$E_7$ & $(1,0,0,0,0,0,1)$ & $\cO_{D_6A_1}$ & $t^+_{D_6A_1}$ & 48 & $\Spin_{12}\times\SL_2$ & $(1,0,0,0,0,0 \,|\, 0)$ & 12\\
			$E_7$ & $(0,0,0,0,1,0,0)$ & $\cO_{D_6A_1}$ & $t^+_{D_6A_1}$ & $-$144 & $\Spin_{12}\times\SL_2$ & $(1,0,0,0,0,0 \,|\, 2)$ & 36\\
			$E_7$ & $(0,0,0,0,0,1,1)$ & $\cO_{D_6A_1}$ & $t^+_{D_6A_1}$ & 128 & $\Spin_{12}\times\SL_2$ & $(0,0,0,0,0,1 \,|\, 0)$ & 32\\
			$E_7$ & $(1,1,0,0,0,0,0)$ & $\cO_{D_6A_1}$ & $t^+_{D_6A_1}$ & 24 & $\Spin_{12}\times\SL_2$ & $(0,0,0,0,0,0 \,|\, 5)$ & 6\\
			\midrule
			$E_7$ & $(0,0,0,0,0,0,0)$ & $W\rho$ & $C_2$ & 1 & $\SL_8$ & $(0,0,0,0,0,0,1)$ & 8\\
			$E_7$ & $(1,0,0,0,0,0,0)$ & $W\rho$ & $C_2$ & $-$7 & $\SL_8$ & $(0,0,0,0,1,0,0)$ & 56\\
			$E_7$ & $(0,0,0,0,0,0,2)$ & $W\rho$ & $C_2$ & $-$21 & $\SL_8$ & $(0,0,0,0,0,1,1)$ & 168\\
			$E_7$ & $(0,0,0,0,0,1,0)$ & $W\rho$ & $C_2$ & 27 & $\SL_8$ & $(0,1,0,0,0,0,1)$ & 216\\
			$E_7$ & $(2,0,0,0,0,0,0)$ & $W\rho$ & $C_2$ & 63 & $\SL_8$ & $(0,0,0,1,0,0,1)$ & 504\\
			$E_7$ & $(0,0,1,0,0,0,0)$ & $W\rho$ & $C_2$ & $-$35 & $\SL_8$ & $(1,0,0,0,0,0,2)$ & 280\\
			\midrule
			$E_8$ & $(0,0,0,0,0,0,1,1)$ & $\cO_{E_7A_1}$ & $t_{E_7A_1}$ & 4\,096 & $E_7\times\SL_2$ & $(0,0,0,0,0,0,0 \,|\, 1)$ & 2\\
			$E_8$ & $(0,1,0,0,0,0,0,1)$ & $\cO_{E_7A_1}$ & $t_{E_7A_1}$ & $-$8\,192 & $E_7\times\SL_2$ & $(0,0,0,0,0,0,0 \,|\, 3)$ & 4\\
			$E_8$ & $(1,1,0,0,0,0,0,0)$ & $\cO_{E_7A_1}$ & $t_{E_7A_1}$ & 12\,288 & $E_7\times\SL_2$ & $(0,0,0,0,0,0,0 \,|\, 5)$ & 6\\
			$E_8$ & $(1,0,0,0,0,0,1,1)$ & $\cO_{E_7A_1}$ & $t_{E_7A_1}$ & 114\,688 & $E_7\times\SL_2$ & $(0,0,0,0,0,0,1 \,|\, 0)$ & 56\\
			$E_8$ & $(1,0,1,0,0,0,0,0)$ & $\cO_{E_7A_1}$ & $t_{E_7A_1}$ & $-$16\,384 & $E_7\times\SL_2$ & $(0,0,0,0,0,0,0 \,|\, 7)$ & 8\\
			$E_8$ & $(0,0,0,0,1,0,0,1)$ & $\cO_{E_7A_1}$ & $t_{E_7A_1}$ & $-$344\,064 & $E_7\times\SL_2$ & $(0,0,0,0,0,0,1 \,|\, 2)$ & 168\\
			\midrule
			$E_8$ & $(0,0,0,0,0,0,0,0)$ & $W\rho$ & $C_2$ & 1 & $\Spin_{16}$ & $(1,0,0,0,0,0,0,0)$ & 16\\
			$E_8$ & $(0,0,0,0,0,0,0,1)$ & $W\rho$ & $C_2$ & $-$8 & $\Spin_{16}$ & $(0,0,0,0,0,0,1,0)$ & 128\\
			$E_8$ & $(1,0,0,0,0,0,0,0)$ & $W\rho$ & $C_2$ & 35 & $\Spin_{16}$ & $(0,0,1,0,0,0,0,0)$ & 560\\
			$E_8$ & $(0,0,0,0,0,0,0,2)$ & $W\rho$ & $C_2$ & 120 & $\Spin_{16}$ & $(1,0,0,0,0,0,0,1)$ & 1\,920\\
			$E_8$ & $(0,0,0,0,0,0,1,0)$ & $W\rho$ & $C_2$ & $-$84 & $\Spin_{16}$ & $(1,1,0,0,0,0,0,0)$ & 1\,344\\
			$E_8$ & $(0,1,0,0,0,0,0,0)$ & $W\rho$ & $C_2$ & 50 & $\Spin_{16}$ & $(3,0,0,0,0,0,0,0)$ & 800\\
			\bottomrule
		\end{tabular}
		\medskip
		\caption{Single-term data (Theorems~\ref{thm:principal} and~\ref{thm:matched}) for the
			representations of Tables~\ref{tab:E6samples}--\ref{tab:E8samples}: the highest weight
			$\mu^*=\frac12w\nu-\rho_\cO$ of $H_\cO$, in the basis of fundamental weights for the
			simple roots of Table~\ref{tab:Bsimple} (a bar separates the factors), and its
			dimension $d_\lambda$. In each row $\chi_\lambda(t)=\pm\kappa_t d_\lambda$.}
		\label{tab:single}
	\end{table}
	
	\clearpage
	\begin{table}[!ht]
		\centering
		\small
		\renewcommand{\arraystretch}{1.15}
		\begin{tabular}{@{}lll@{}}
			\toprule
			$G$ & orbit & simple roots of $B_\cO^+$ in Bourbaki's order\\
			\midrule
			$E_6$ & $\cO_{D_5}$ & $D_5$: $\alpha_1+\alpha_3$, $\alpha_2+\alpha_4$, $\alpha_5$, $\alpha_6$,
			$\alpha_3+\alpha_4$\\
			& $W\rho$ & $A_5+A_1$: $\gamma_1,\dots,\gamma_5$ and $\gamma_0$ of Table~\ref{tab:gamma}\\
			$E_7$ & $\cO_{E_6}$ & $E_6$: $\alpha_6+\alpha_7$, $\alpha_1$, $\alpha_4+\alpha_5$,
			$\alpha_3$, $\alpha_2+\alpha_4$, $\alpha_5+\alpha_6$\\
			& $\cO_{D_6A_1}$ & $D_6$: $\alpha_4+\alpha_5$, $\alpha_1+\alpha_3$, $\alpha_2+\alpha_4$,
			$\alpha_5+\alpha_6$, $\alpha_7$, $\alpha_3+\alpha_4$;\ $A_1$:
			$\alpha_2+\alpha_3+\alpha_4+\alpha_5$\\
			& $W\rho$ & $A_7$: $\gamma_1,\dots,\gamma_7$ of Table~\ref{tab:gamma}\\
			$E_8$ & $\cO_{E_7A_1}$ & $E_7$: $\alpha_8$, $\alpha_3+\alpha_4$, $\alpha_7$,
			$\alpha_5+\alpha_6$, $\alpha_2+\alpha_4$, $\alpha_1+\alpha_3$, $\alpha_4+\alpha_5$;\\
			& & $A_1$: $\alpha_2+\alpha_3+\alpha_4+\alpha_5$\\
			& $W\rho$ & $D_8$: $\gamma_1,\dots,\gamma_8$ of Table~\ref{tab:gamma}\\
			\bottomrule
		\end{tabular}
		\medskip
		\caption{Simple roots of the dual centralizers at the base points of
			Table~\ref{tab:orbits}, used for the labels $\mu^*$ in Table~\ref{tab:single}.}
		\label{tab:Bsimple}
	\end{table}

	\section*{Acknowledgements}
	The author thanks Prof.~Dipendra Prasad for his guidance and encouragement.

	\section*{Statements and Declarations}
	
	\subsection*{Funding}
	No funding was received to assist with the preparation of this manuscript.
	
	\subsection*{Competing interests}
	The author has no relevant financial or non-financial interests to disclose.

	\subsection*{Data availability}
	\textbf{Online Resource 1.} The archive \texttt{ESM\_1.zip} contains the verification programs,
	the computation logs and the complete character tables for highest
	weights with coefficients in $\{0,1\}$.
	
	\section*{Declaration of generative AI use in manuscript preparation}
	The author used ChatGPT to conduct numerical experiments, check formulas,
	search the literature and improve the presentation of the manuscript.
	Some of the patterns studied in this paper were first observed through
	these experiments. All theorems were proved by the author. The author
	has reviewed the entire manuscript and takes full responsibility for
	its content.

\end{document}